\documentclass[12pt,a4paper]{scrartcl}

\usepackage[main=english]{babel}

\usepackage{amsmath}
\usepackage{amsfonts}
\usepackage{lmodern}
\usepackage{microtype}
\usepackage{csquotes}

\usepackage{tabularray}
\UseTblrLibrary{booktabs}
\usepackage[shortlabels]{enumitem}
\setlist{itemsep=2pt}
\setlist{parsep=3pt}
\numberwithin{table}{section}

\usepackage[amsmath,thmmarks,hyperref]{ntheorem}
\usepackage{needspace}

\makeatletter
\newtheoremstyle{mystyle}%
  {\item[\hskip\labelsep \theorem@headerfont (##2)\ ##1\theorem@separator]}%
  {\item[\hskip\labelsep \theorem@headerfont (##2)\ ##1:\ ##3\theorem@separator]}
\makeatother

\theoremstyle{mystyle}
\theorembodyfont{\upshape}
\theoremseparator{.}
\theoremsymbol{\ensuremath{\diamond}}
\newtheorem{theorem}{Theorem}[section]
\newtheorem{lemma}[theorem]{Lemma}
\newtheorem{fact}[theorem]{Fact}
\newtheorem{corollary}[theorem]{Corollary}
\newtheorem{proposition}[theorem]{Proposition}
\newtheorem{definition}[theorem]{Definition}
\newtheorem{remark}[theorem]{Remark}
\newtheorem{example}[theorem]{Example}

\theoremheaderfont{\itshape}
\theorembodyfont{\upshape}
\theoremstyle{nonumberplain}
\theoremseparator{.}
\theoremsymbol{\rule{1ex}{1ex}}
\newtheorem{proof}{Proof}

\newcommand{\thmheadernewline}{\Needspace*{3\baselineskip}\leavevmode\par\nobreak\noindent\ignorespaces}
\newcommand{\thmref}[1]{\text{\textbf{(\ref{#1})}}}

\usepackage[
  backend=biber,
  datamodel=reviewids,
  style=numeric,
  giveninits = true,
  sorting = ndt,
  maxnames = 8,
  sortlocale = en_US,
  doi=false
]{biblatex}

\DeclareFieldFormat{zblnumber}{%
  \textsc{Zbl}\addcolon\space
  \href{https://zbmath.org/#1}{\nolinkurl{#1}}%
}

\DeclareFieldFormat{mrnumber}{%
  \textsc{MR}\addcolon\space
  \href{https://mathscinet.ams.org/mathscinet/article?mr=#1}{\nolinkurl{#1}}%
}

\newbibmacro*{mathlinks}{%
  \printfield{zblnumber}%
  \newunit\newblock
  \printfield{mrnumber}%
}

\renewbibmacro*{doi+eprint+url}{%
  \iftoggle{bbx:doi}
    {\printfield{doi}}
    {}%
  \newunit\newblock
  \usebibmacro{mathlinks}%
  \newunit\newblock
  \iftoggle{bbx:eprint}
    {\usebibmacro{eprint}}
    {}%
  \newunit\newblock
  \iftoggle{bbx:url}
    {\usebibmacro{url+urldate}}
    {}%
}

\newbibmacro{string+doi}[1]{%
  \iffieldundef{doi}{#1}{\href{https://doi.org/\thefield{doi}}{#1}}}
\DeclareFieldFormat{title}{\usebibmacro{string+doi}{\mkbibemph{#1}}}
\DeclareFieldFormat[article]{title}{\usebibmacro{string+doi}{\mkbibquote{#1}}}

\AtEveryBibitem{\clearfield{day}}

\usepackage{hyperref}

\addtokomafont{disposition}{\rmfamily}
\newcommand{\inlineheading}[1]{\par\medskip\noindent\emph{#1.}\enspace}

\newcommand{\F}{\mathbb{F}}
\newcommand{\qnumb}[2]{[#1]_{#2}}
\providecommand{\abs}[1]{\left\lvert#1\right\rvert}
\DeclareMathOperator{\Der}{Der}
\DeclareMathOperator{\PGL}{PGL}
\DeclareMathOperator{\PG}{PG}

\title{Partial symplectic polarities}
\author{%
	Michael Kiermaier%
	\thanks{
		University of Bayreuth, Institute for Mathematics, 95440 Bayreuth, Germany
		\newline
		email:~\texttt{michael.kiermaier@uni-bayreuth.de}
		\newline
		homepage:~\url{https://mathe2.uni-bayreuth.de/michaelk/}
	}
}

\newcommand{\cA}{\mathcal{A}}
\newcommand{\cC}{\mathcal{C}}
\newcommand{\cD}{\mathcal{D}}
\newcommand{\cN}{\mathcal{N}}
\newcommand{\cP}{\mathcal{P}}
\newcommand{\cS}{\mathcal{S}}
\newcommand{\cX}{\mathcal{X}}
\newcommand{\qn}[1]{\qnumb{#1}{q}}
\newcommand{\symdiff}{\mathbin{\triangle}}

\begin{document}

\maketitle

\begin{abstract}
	Let $V$ be an $n$-dimensional vector space over $\F_q$, with $n \geq 4$ even.
	A partial symplectic polarity of $\PG(V)$ is an injective map $\pi$ from a set $\cA$ of points to the hyperplanes such that each $P \in \cA$ lies in $\pi(P)$ and, for $P,Q \in \cA$, we have $Q \in \pi(P)$ if and only if $P \in \pi(Q)$.
	We prove that $\pi$ extends to a unique symplectic polarity whenever fewer than $2q^{n-2}$ points are missing from $\cA$.
	This bound is sharp, and we describe all non-extendable examples with exactly $2q^{n-2}$ missing points.
	For $q \geq 3$ or $n = 4$, the extremal example is unique up to isomorphism; for $q = 2$ and $n \geq 6$, there are non-isomorphic examples, all with a hyperplane as their domain.

	Furthermore, we apply our results to the existence problem for $q$-analogs of the Fano plane.
	For every hyperplane $H$ of the ambient space, we give an explicit lower bound on the number of non-$\alpha$-points, that is, of the points with a non-Desarguesian derived line spread.
	The bound holds for arbitrary $q$ and is asymptotic to half the number of points of a hyperplane.
	A point of $H$ is called a focal point in $H$ if the blocks in $H$ through it span a $5$-subspace, a local necessary condition for being an $\alpha$-point.
	For $q$ prime or even, the same bound holds for the number of non-focal points in $H$.
\end{abstract}


\pagebreak

\section{Introduction}

Let $V$ be an $n$-dimensional vector space over $\F_q$, where $q$ is a prime power.
A symplectic polarity of $\PG(V)$ is determined by the map sending a point $P$ to its polar hyperplane $P^\perp$.
This map is injective, each point $P$ lies in $P^\perp$, and, for points $P,Q$, we have $Q \in P^\perp$ if and only if $P \in Q^\perp$.
In this article, we study the converse question for partial data:
\begin{quote}
	Suppose that we only know a map $\pi$ from a set $\cA$ of points to the hyperplanes having the three properties above on $\cA$.
	When is $\pi$ the restriction of a symplectic polarity?
\end{quote}
We call such a map a \emph{partial symplectic polarity} and measure its size by the number of points outside $\cA$, which we call \emph{holes}.
Among all non-extendable partial symplectic polarities of $\PG(V)$, let $\tau_q(n)$ be the minimum number of holes.
For the study of partial symplectic polarities, we assume that $n \geq 4$ is even; symplectic polarities exist only in even dimension, and the case $n = 2$ is trivial (Remark~\thmref{rem:n2}).

\inlineheading{Results on partial symplectic polarities}
Write $\qn{k} = (q^k-1)/(q-1)$ for the number of points of a $k$-dimensional space.
Two distinct symplectic polarities assign the same polar hyperplane to at most $\qn{n-2} + q + 1$ points (Lemma~\thmref{lem:agreement}), so a partial symplectic polarity with at most $2q^{n-2}$ holes has at most one extension.
If we interchange the polar hyperplanes of two distinct orthogonal points and delete the points in the symmetric difference of these hyperplanes, we obtain a partial symplectic polarity with $2q^{n-2}$ holes and no extension (the transposition construction in Example~\thmref{ex:swap}).
Our main result (Theorem~\thmref{thm:exact}) is the sharp extension result
\[
	\tau_q(n) = 2q^{n-2},
\]
without any further restriction on $n$ and $q$: every partial symplectic polarity with fewer than $2q^{n-2}$ holes extends to a unique symplectic polarity, and the transposition construction shows that this is best possible.
Moreover, we determine the extremal examples.
For $q \geq 3$ or $n = 4$, every non-extendable partial symplectic polarity with $2q^{n-2}$ holes arises from this construction, and all such examples are isomorphic.
For $q = 2$ and $n \geq 6$, the domain of such a partial symplectic polarity is always a hyperplane, and Proposition~\thmref{prop:binary-boundary} gives an explicit description, which includes examples not arising from the transposition construction.

The main difficulty in proving the extension theorem is that reciprocity of incidences determines only whether the evaluations of the defining linear forms vanish, whereas an alternating form requires these evaluations to be negatives of one another after normalization.
The binary case reduces directly to linear algebra (Section~\ref{sec:binary}).
For $q \geq 3$, our proof proceeds in two stages: first, we reconstruct a symplectic polarity which agrees with the given partial one on sufficiently many points, exploiting the geometry of the lines through a fixed point (Section~\ref{sec:lines}).
We then use stability estimates to show that every non-extendable example at the sharp threshold arises from the transposition construction (Section~\ref{sec:proofs}).
The reconstruction step also works for much larger numbers of holes, a feature which is essential to the application below.

\inlineheading{Application to $q$-analogs of the Fano plane}
For $n = 7$, a $q$-analog of the Fano plane is a set $\cD$ of $3$-subspaces (blocks) of $V$ such that every $2$-subspace is contained in exactly one block.
The question of its existence was raised by Ray-Chaudhuri in 1972 \cite[Prob.~28]{Berge-RayChaudhuri-1974-LNMa411:278-287}.
It is open for every prime power $q$, and the binary case is a well-known problem in the theory of subspace designs, see the survey \cite{Braun-Kiermaier-Wassermann-2018-SignalsCommunTechnol:171-211} and, for example, \cite{Braun-Kiermaier-Nakic-2016-EuJC51:443-457, Honold-Kiermaier-2016, Kiermaier-Kurz-Wassermann-2018-DCC86[2]:239-250, Heinlein-Kiermaier-Kurz-Wassermann-2019-AiMoC13[3]:457-475}.
Following \cite{Heden-Sissokho-2016-ArsComb124:161-164, Kiermaier-2022-DCC90[6]:1335-1345}, a point $P$ is called an $\alpha$-point if the line spread $\{B/P : B \in \cD,\ P \leq B\}$ of $V/P$ is geometric (Desarguesian).
Thomas~\cite{Thomas-1996-GeomDed63[3]:247-253} showed that not all points can be $\alpha$-points.
Symplectic polarities already play a central role in his proof \cite[Lem.~2.2]{Thomas-1996-GeomDed63[3]:247-253}.
For $q = 2$, Heden and Sissokho~\cite[Th.~2]{Heden-Sissokho-2016-ArsComb124:161-164} showed that every hyperplane contains a non-$\alpha$-point.
In \cite{Kiermaier-2022-DCC90[6]:1335-1345}, it was shown that a hyperplane consisting of $\alpha$-points implies a partition of the line set of the generalized quadrangle $W(q)$ into spreads, which is impossible for $q$ prime or even, thereby generalizing the result of Heden and Sissokho to these values of $q$.
The notions of $\beta$-flats and focal points were introduced in \cite[Sec.~3]{Kiermaier-2022-DCC90[6]:1335-1345}: a $\beta$-flat is a $5$-subspace whose blocks all pass through a common point, the \emph{focal point}.

Being an $\alpha$-point is a global property referring to the entire derived spread, whereas being a focal point in a hyperplane $H$ is a local property determined by the blocks in $H$ through the point.
A point is an $\alpha$-point if and only if it is a focal point in every hyperplane containing it (Lemma~\thmref{lem:alpha-local}).
In any hyperplane $H$, the focal points and their $\beta$-flats define a partial symplectic polarity (Lemma~\thmref{lem:focal-partial-polarity}).
This allows us to combine our reconstruction theory with a geometric restriction on agreement, based on the intersection properties of spreads of $W(q)$.
In this way, we deduce that every hyperplane contains at least $\nu_q$ non-$\alpha$-points, and, for $q$ prime or even, the same bound holds for the number of non-focal points.
For $q \geq 5$, we have
\[
	\nu_q = 1 + \lceil q/2\rceil q^4 - 2q^3.
\]
In particular, $\nu_q$ is asymptotic to half the number of points of a hyperplane (Theorem~\thmref{thm:alpha}, which also gives bounds for $q \in \{2,3,4\}$).
For $q \geq 3$, this substantially strengthens the bounds established in the earlier results just described.
For $q = 2$, Kurz~\cite{Kurz-2026-arXiv:2611.30333} obtained much stronger bounds by studying non-focal points in hyperplane sections, and Braun~\cite{Braun-2026-arXiv:2612.20612} improved the bound on the total number of $\alpha$-points; we do not pursue the binary application further here.

\inlineheading{Related work}
A version of the fundamental theorem of projective geometry for nondegenerate partial lineations between Desarguesian projective spaces is given in \cite{Faure-2002-ArchMath79[4]:308-316}, where such maps are described by generalized semilinear maps; see also the references therein.
Partial maps from subspaces to hyperplanes satisfying linearity and reciprocity conditions appear as generalized polarities in \cite{Havlicek-Zanella-2008-ResultsMath51[3-4]:261-274}.
In contrast to these approaches, our definition of a partial symplectic polarity does not impose any linearity or collinearity-preserving condition on the partial map.
For $n = 4$, a closely related extension problem for sets of lines was studied by Metsch and Storme \cite{Metsch-Storme-2002-DM255[1-3]:287-296}.
A linear complex of $\PG(3,q)$ is the set of totally isotropic lines of a symplectic polarity, and a partial linear complex is a set of lines such that the lines in any plane are concurrent and the lines through any point are coplanar.
Metsch and Storme showed that a partial linear complex which is not contained in a linear complex has at most $q^3 + 3$ lines \cite[Th.~1.1]{Metsch-Storme-2002-DM255[1-3]:287-296}.
Their extremal construction adjoins two mutually polar hyperbolic lines to a linear complex, retaining only a set of $q+1$ mutually skew lines among the $(q+1)^2$ lines meeting both.
For $q \neq 3$, every extremal example arises in this way.%
\footnote{
	The claim of projective uniqueness in the abstract of \cite{Metsch-Storme-2002-DM255[1-3]:287-296} is not supported by \cite[Th.~1.1]{Metsch-Storme-2002-DM255[1-3]:287-296} and does not hold for $q \geq 4$.
	Indeed, distinct linear complexes have at most $(q+1)^2$ common lines: at each point, there is exactly one common line unless the two polar hyperplanes agree, in which case there are $q+1$; by Lemma~\thmref{lem:agreement}, at most $2(q+1)$ points are of the latter kind.
	Counting point-line incidences and dividing by $q+1$ gives the bound.
	As an extremal example shares $q^3+1$ lines with its initial linear complex, two candidates for the initial complex would have at least $q^3-1 > (q+1)^2$ common lines.
	Hence, the initial complex and the unordered pair of adjoined lines are uniquely determined.
	The choice of the $q+1$ mutually skew transversals amounts to a bijection between the points of the two adjoined lines.
	Whether this bijection is a projectivity is invariant under ambient collineations: their restrictions to the two lines have the same associated field automorphism, and interchanging the lines merely inverts the bijection.
	Both projective and non-projective bijections exist for $q \geq 4$, as the order $q(q^2-1)$ of the projectivity group of a line is smaller than $(q+1)!$.}
The proof of Metsch and Storme exhibits a close parallel with our stability and reconstruction arguments.
Under the Klein correspondence, a linear complex corresponds to a non-tangent hyperplane section of the Klein quadric.
Each point representing a line of the partial complex outside such a hyperplane forces many points of an associated hyperbolic solid of the hyperplane to be absent, and at most two exceptional points give rise to the same solid.
This yields a gap in the possible intersection sizes \cite[Lems.~2.3 and~2.4]{Metsch-Storme-2002-DM255[1-3]:287-296}, much as in our stability argument (Section~\ref{sec:psp}), reducing the proof to finding a sufficiently large intersection.
Characterizations of symplectic polar spaces by hyperplanes and hyperbolic lines are given in \cite{Cardinali-Cuypers-Giuzzi-Pasini-2023-AdvGeom23[2]:281-292}, and polar spaces with a hyperplane removed are studied in \cite{Cohen-Shult-1990-GeomDed35[1-3]:43-76}.
We are not aware of a treatment of the extension problem considered here.

\inlineheading{Organization}
Section~\ref{sec:prelim} collects counting lemmas and the agreement bound for two symplectic polarities.
Section~\ref{sec:psp} introduces partial symplectic polarities, the transposition construction, and stability estimates.
Sections~\ref{sec:binary} to~\ref{sec:proofs} prove the extension theorem and determine the extremal examples.
Section~\ref{sec:application} deals with the application to $q$-analogs of the Fano plane.
Section~\ref{sec:conclusion} contains concluding remarks.

\section{Preliminaries}
\label{sec:prelim}

All dimensions are vector space dimensions.
The $1$-, $2$-, $3$- and $4$-subspaces are called points, lines, planes, and solids, and the $(n-1)$-subspaces of an $n$-dimensional space are called hyperplanes.
The number $\qn{k}$ is also the number of hyperplanes of $V$ containing a fixed $(n-k)$-subspace.
We identify point sets of subspaces with the subspaces whenever taking unions, differences, or cardinalities of point sets.

\subsection{Counting}

We will need two complementary estimates involving the holes.
The first bounds the number of hyperplanes in which the remaining points fail to span the hyperplane; the second ensures that a suitable reference hyperplane can be chosen with a number of holes close to the average.
Both follow from the regularity of point--hyperplane incidence.

The following estimate is a special case of the Chung--Erd\H{o}s inequality \cite[Eq.~(4)]{Chung-Erdős-1952-TAMS72[1]:179-186} and is equivalent to Johnson's bound for binary constant-weight codes \cite[Th.~3]{Johnson-1962-IRETransInformTheory8[3]:203-207}.

\begin{fact}\label{fct:set-packing}
	Let $A_1,\ldots,A_b$ be subsets of a finite set $\Omega$, where $b \geq 1$.
	Suppose that $\#A_i \geq a > 0$ for all $i$, where $a$ is an integer, and $\#(A_i \cap A_j) \leq \lambda$ for $i \neq j$, where $\lambda \geq 0$.
	Then
	\[
		\#\Omega \geq \frac{ba^2}{a+(b-1)\lambda}.
	\]
\end{fact}

\begin{proof}
	By passing to subsets, we may assume that $\#A_i = a$ for all $i$.
	Put $d(z) = \#\{i : z \in A_i\}$ for $z \in \Omega$.
	The Cauchy--Schwarz inequality gives
	\[
		(ba)^2 = \Bigl(\sum_{z \in \Omega} d(z)\Bigr)^2
			\leq \#\Omega\sum_{z \in \Omega} d(z)^2
			\leq \#\Omega\bigl(ba+b(b-1)\lambda\bigr).
	\]
	Here, the last inequality uses $\sum_{z \in \Omega} d(z)^2 = ba+2\sum_{i<j}\#(A_i \cap A_j)$.
	Dividing by $b(a+(b-1)\lambda)$ gives the assertion.
\end{proof}

\begin{lemma}\label{lem:packing}
	Let $U$ be an $m$-dimensional vector space over $\F_q$, where $m \geq 3$, and let $\cP$ be a set of $s$ points of $U$.
	Suppose that $H_1,\ldots,H_h$ are distinct hyperplanes of $U$, and that for each $i$, there is a hyperplane $W_i$ of $H_i$ with $H_i \setminus W_i \subseteq \cP$.
	Then
	\[
		h(q^{m-1} - s) \leq (q-1)s.
	\]
	In particular, if $s < q^{m-1}$, the number of hyperplanes $H$ of $U$ for which $H \setminus \cP$ does not span $H$ is at most $(q-1)s/(q^{m-1}-s)$.
\end{lemma}

\begin{proof}
	Put $A_i = H_i \setminus W_i$, so $\#A_i = q^{m-2}$.
	For $i \neq j$, the intersection $H_i \cap H_j$ has dimension $m-2$, and the restriction of a linear form defining $W_i$ to $H_i \cap H_j$ either vanishes or has a kernel of dimension $m-3$.
	So $\#(A_i \cap A_j) \leq q^{m-3}$.
	If $h > 0$, Fact~\thmref{fct:set-packing} with $\Omega = \cP$, $a = q^{m-2}$ and $\lambda = q^{m-3}$ gives $hq^{m-1} \leq s(q+h-1)$, as claimed; the case $h = 0$ is trivial.
	For the second assertion, choose $W_i$ to contain all points of $H_i$ outside $\cP$.
\end{proof}

The next estimate follows from the standard equations for the hyperplane spectrum; see~\cite[Lem.~6]{Honold-Kiermaier-Kurz-2018-SignalsCommunTechnol:131-170}.

\begin{fact}\label{fct:variance}
	Let $\cP$ be a set of $s$ points of $V$ and $y_H = \#(\cP \cap H)$ for each hyperplane $H$.
	Then, with $\mu = s\qn{n-1}/\qn{n}$, we have
	\[
		\sum_{H} (y_H - \mu)^2 = q^{n-2}s\Bigl(1-\frac{s}{\qn{n}}\Bigr).
	\]
	In particular, among any $\qn{n}-s > 0$ distinct hyperplanes, there is one for which
	\[
		\abs{y_H - \mu} \leq \sqrt{\frac{q^{n-2}s}{\qn{n}}}.
	\]
\end{fact}

\begin{proof}
	Each point is in $\qn{n-1}$ hyperplanes, and each pair of distinct points is in $\qn{n-2}$ hyperplanes, so
	\[
		\sum_H y_H = s\qn{n-1}
		\qquad\text{and}\qquad
		\sum_H y_H(y_H-1) = s(s-1)\qn{n-2}.
	\]
	Using $\qn{n-1}^2 = q^{n-2} + \qn{n}\qn{n-2}$ and $\qn{n-1} - \qn{n-2} = q^{n-2}$, we get
	\[
		\sum_H (y_H - \mu)^2
			= s\qn{n-1} + s(s-1)\qn{n-2} - s^2 \frac{\qn{n-1}^2}{\qn{n}}
			= q^{n-2}s\Bigl(1-\frac{s}{\qn{n}}\Bigr).
	\]
	The mean square deviation over the given hyperplanes is bounded by the sum over all hyperplanes divided by $\qn{n}-s$, giving the second assertion.
\end{proof}

\subsection{Symplectic polarities}

Let $f$ be an alternating bilinear form on $V$.
For a subspace $U$, we write $U^\perp = \{v \in V : f(u,v) = 0 \text{ for all } u \in U\}$.
If $f$ is nondegenerate, $U \mapsto U^\perp$ is a symplectic polarity, and every symplectic polarity of $\PG(V)$ arises from a nondegenerate alternating form, which is unique up to a nonzero scalar.
A subspace $U$ is totally isotropic if $U \leq U^\perp$; a line which is not totally isotropic is called hyperbolic.
If $n = 4$ and $f$ is nondegenerate, the points and totally isotropic lines form the generalized quadrangle $W(q)$, and a spread of $W(q)$ is a set of $q^2+1$ totally isotropic lines partitioning the point set.

To control the uniqueness of extensions, we bound the number of agreement points of two distinct symplectic polarities.
The idea is to express one of the corresponding alternating forms in terms of the other by a linear map.
Agreement points then correspond to eigenvectors, and the even rank of alternating forms restricts the possible dimensions of the eigenspaces.

\begin{lemma}\label{lem:agreement}
	Let $\perp_1$ and $\perp_2$ be distinct symplectic polarities of $\PG(V)$.
	Then the number of points $P$ with $P^{\perp_1} = P^{\perp_2}$ is at most $\qn{n-2} + q + 1$, and at most $\qn{n-2}$ if $q = 2$.
	Both bounds are attained.
\end{lemma}

\begin{proof}
	Let $f_1, f_2$ be nondegenerate alternating forms of $\perp_1, \perp_2$, and let $T$ be the linear map with $f_2(u,v) = f_1(Tu,v)$.
	Then $T$ is invertible, and, for a point $P = \langle u \rangle$, we have $P^{\perp_1} = P^{\perp_2}$ if and only if $Tu = \lambda u$ for some $\lambda \in \F_q^*$.
	For $\lambda \in \F_q^*$, the form $f_2 - \lambda f_1$ is alternating.
	It is nonzero, since ${\perp}_1 \neq {\perp}_2$, and its radical is $E_\lambda = \ker(T-\lambda\operatorname{id}_V)$.
	As the rank of a nonzero alternating form is even and positive, $d_\lambda = \dim(E_\lambda)$ is even and $d_\lambda \leq n-2$.
	The agreement points are the points of the subspaces $E_\lambda$, whose sum is direct, so $\sum_\lambda d_\lambda \leq n$.
	For $q = 2$, the only possible nonzero eigenvalue is $1$, and we get at most $\qn{n-2}$ points.
	For $q \geq 3$, let $d$ be the largest $d_\lambda$.
	As $\qn{a} + \qn{b} \leq \qn{a+b}$, the other eigenspaces contribute at most $\qn{n-d}$ points, so there are at most $\qn{d} + \qn{n-d}$ agreement points if $d \geq 2$, and none if $d = 0$.
	For $2 \leq d \leq n-2$, we have $\qn{d} + \qn{n-d} - \qn{2} - \qn{n-2} = -(q^d - q^2)(q^{n-d-2} - 1)/(q-1) \leq 0$.

	For $q \geq 3$, split $V$ into two mutually orthogonal nondegenerate subspaces $E,L$ of dimensions $n-2$ and $2$ with respect to $f_1$.
	Define $f_2$ as the orthogonal sum of $f_1|_{E \times E}$ and $cf_1|_{L \times L}$ for $c \in \F_q \setminus \{0,1\}$.
	For $q = 2$, choose a basis $e_1, e_1', \ldots, e_{n/2}, e_{n/2}'$ with $f_1(e_i,e_j) = f_1(e_i',e_j') = 0$ and $f_1(e_i,e_j') = \delta_{ij}$, let $T$ be the identity on all basis vectors except $Te_1' = e_1' + e_2$ and $Te_2' = e_2' + e_1$, and put $f_2(u,v) = f_1(Tu,v)$.
	Writing $u = \sum_i (a_i e_i+b_i e_i')$, we get $f_1(Tu-u,u) = b_1b_2+b_2b_1 = 0$, and $T-\operatorname{id}_V$ has rank $2$.
	Thus, $f_2$ is alternating and nondegenerate, since $T$ is invertible, and the agreement points are the points of the $(n-2)$-subspace $\ker(T-\operatorname{id}_V)$.
\end{proof}

More generally, by a theorem of Gow and Laffey~\cite[Th.~1]{Gow-Laffey-1984-LAA63:119-132}, all elementary divisors of the linear map $T$ in the proof of Lemma~\thmref{lem:agreement} occur with even multiplicity.
The theorem applies, since $f_1(Tu,u) = f_2(u,u) = 0$ for all $u \in V$.

\section{Partial symplectic polarities}
\label{sec:psp}

\begin{definition}\label{def:psp}
	A \emph{partial symplectic polarity} of $\PG(V)$ is a pair $(\cA, \pi)$, where $\cA$ is a set of points and $\pi$ maps every $P \in \cA$ to a hyperplane $\pi(P)$ such that
	\begin{enumerate}[(P1)]
		\item\label{def:psp:selfpolar}
			$P \in \pi(P)$ for all $P \in \cA$,
		\item\label{def:psp:symmetric}
			$Q \in \pi(P) \Leftrightarrow P \in \pi(Q)$ for all $P, Q \in \cA$,
		\item\label{def:psp:injective}
			$\pi$ is injective.
	\end{enumerate}
	The hyperplane $\pi(P)$ is called the \emph{assigned hyperplane} of $P$.
	The points outside $\cA$ are called \emph{holes}; their set is denoted by $\cX$, and $x = \#\cX$.
	An \emph{extension} of $(\cA,\pi)$ is a symplectic polarity $\perp$ of $\PG(V)$ with $P^\perp = \pi(P)$ for all $P \in \cA$.
\end{definition}

The restriction of a symplectic polarity to any set of points is a partial symplectic polarity.

\begin{remark}\label{rem:n2}
	For $n = 2$, the hyperplanes are the points, so \ref{def:psp:selfpolar} forces $\pi(P) = P$ for all $P \in \cA$.
	Since every point is its own polar hyperplane with respect to the unique symplectic polarity of $\PG(V)$, every partial symplectic polarity extends, and there is nothing to prove.
	This is why we assume $n \geq 4$.
\end{remark}
For a hyperplane $H$, put $x_H = \#(\cX \cap H)$.

\begin{corollary}\label{cor:uniqueness}
	A partial symplectic polarity with $x < q^{n-1} + q^{n-2} - q - 1$ holes, or with $x < 3 \cdot 2^{n-2}$ holes if $q = 2$, has at most one extension.
	These bounds are sharp.
\end{corollary}

\begin{proof}
	Two extensions agree at all points of $\cA$, and $\#\cA = \qn{n} - x$.
	Since $\qn{n} - \qn{n-2} = q^{n-1} + q^{n-2}$, Lemma~\thmref{lem:agreement} gives the claim.
	For sharpness, restrict $\perp_1$ to the agreement points of a pair of distinct symplectic polarities $\perp_1$, $\perp_2$ attaining the bound in Lemma~\thmref{lem:agreement}.
\end{proof}

\begin{example}\label{ex:swap}
	Let $\perp$ be a symplectic polarity of $\PG(V)$ and let $P \neq Q$ be points with $Q \in P^\perp$.
	Let $\cX = P^\perp \symdiff Q^\perp$ be the symmetric difference, let $\cA$ be the set of all other points, and put
	\[
		\pi(P) = Q^\perp \qquad\text{and}\qquad \pi(Q) = P^\perp.
	\]
	For $R \in \cA \setminus \{P,Q\}$, put
	\[
		\pi(R) = R^\perp.
	\]
	Since $P$ and $Q$ lie in both $P^\perp$ and $Q^\perp$, they are in $\cA$.
	We call the procedure of obtaining $(\cA,\pi)$ in this way the \emph{transposition construction} at $P$ and $Q$ with respect to $\perp$.
\end{example}

All examples obtained by the transposition construction are isomorphic, that is, any two are mapped onto each other by an element of $\PGL(V)$: any two symplectic polarities of $\PG(V)$ are equivalent under $\PGL(V)$, and, by Witt's theorem, the symplectic group of $\perp$ acts transitively on ordered pairs of distinct orthogonal points.

\begin{proposition}\label{prop:swap}
	The transposition construction yields a partial symplectic polarity with $2q^{n-2}$ holes and no extension.
\end{proposition}

\begin{proof}
	\ref{def:psp:selfpolar} holds for $P$ since $P \in Q^\perp$, for $Q$ since $Q \in P^\perp$, and trivially for the other points.
	\ref{def:psp:injective} holds since $\pi$ is the injective map $R \mapsto R^\perp$ composed with the transposition of $P^\perp$ and $Q^\perp$.
	For \ref{def:psp:symmetric}, only pairs containing $P$ or $Q$ need attention.
	For $R \in \cA \setminus \{P,Q\}$, we have $R \notin P^\perp \symdiff Q^\perp$, so
	\[
		R \in \pi(P) = Q^\perp \iff R \in P^\perp \iff P \in R^\perp = \pi(R),
	\]
	and, in the same way, $R \in \pi(Q) \Leftrightarrow Q \in \pi(R)$.
	Finally, $Q \in Q^\perp = \pi(P)$ and $P \in P^\perp = \pi(Q)$.
	Since $P^\perp \neq Q^\perp$, the number of holes is $2(\qn{n-1} - \qn{n-2}) = 2q^{n-2}$.

	Suppose that $\perp'$ is an extension.
	Then $\perp'$ and $\perp$ agree at the $\qn{n} - 2q^{n-2} - 2$ points of $\cA \setminus \{P,Q\}$.
	As $\qn{n} - 2q^{n-2} - 2 - \qn{n-2} = (q-1)q^{n-2} - 2$, this exceeds the bounds of Lemma~\thmref{lem:agreement}, since $(q-1)q^{n-2} \geq 2q^2 > q + 3$ for $q \geq 3$, and $q^{n-2} \geq 4 > 2$ for $q = 2$.
	So ${\perp}' = {\perp}$, and $\pi(P) = P^{\perp'} = P^\perp \neq Q^\perp$, a contradiction.
\end{proof}

\begin{theorem}\label{thm:exact}
	Let $n \geq 4$ be even, and let $q$ be a prime power.
	Every partial symplectic polarity of $\PG(V)$ with fewer than $2q^{n-2}$ holes extends to a unique symplectic polarity.
	In particular, $\tau_q(n) = 2q^{n-2}$.
	If $q \geq 3$ or $n = 4$, every non-extendable partial symplectic polarity with exactly $2q^{n-2}$ holes arises from the transposition construction.
\end{theorem}

The binary case is proved in Section~\ref{sec:binary}, where we also describe the non-extendable partial symplectic polarities with $2q^{n-2}$ holes for $q = 2$ explicitly (Proposition~\thmref{prop:binary-boundary}).
The proof for $q \geq 3$ begins with two stability estimates.

\subsection{Stability}

For $q \geq 3$ and at the hole counts of Theorem~\thmref{thm:exact}, it suffices to reconstruct a symplectic polarity with sufficiently many agreement points rather than an extension outright.
The key observation is that a deviation between the two forces an entire symmetric difference of hyperplanes to be free of agreement points.

Let $(\cA,\pi)$ be a partial symplectic polarity and $\perp$ a symplectic polarity of $\PG(V)$.
The points $P \in \cA$ with $\pi(P) = P^\perp$ are called \emph{agreement points}, and the other points of $\cA$ are called \emph{deviations} from $\perp$.
Write $\cA_{=}$ for the set of agreement points and $\cA_{\ne} = \cA \setminus \cA_{=}$ for the set of deviations.
Put $e = \#\cA_{\ne}$ and $s = x+e = \qn{n}-\#\cA_{=}$, the number of points which are not agreement points.
For a deviation $P$, put $\Delta_P = \pi(P) \symdiff P^\perp$.
For every agreement point $Q$, \ref{def:psp:symmetric} gives
\[
	Q \in \pi(P) \iff P \in \pi(Q) = Q^\perp \iff Q \in P^\perp.
\]
Thus, $\Delta_P \subseteq \cX \cup \cA_{\ne}$.
Furthermore, $P \notin \Delta_P$ by \ref{def:psp:selfpolar} and $\#\Delta_P = 2q^{n-2}$.

\begin{lemma}\label{lem:deviation}
	With this notation, we have
	\begin{equation}\label{eq:deviation}
		e(q^{n-1}-s) \leq (q-1)s.
	\end{equation}
	Moreover, if $\cA_{\ne}$ is nonempty, we have one of the following:
	\begin{enumerate}[(a)]
		\item\label{lem:deviation:different}
			There are deviations $P,Q$ with $\{\pi(P),P^\perp\} \neq \{\pi(Q),Q^\perp\}$, and $s \geq \min\{3,4-4/q\}q^{n-2}$.
		\item\label{lem:deviation:one}
			All deviations $P$ have the same unordered pair $\{\pi(P),P^\perp\}$, and $x \geq 2q^{n-2}$.
			If $x = 2q^{n-2}$, then $(\cA,\pi)$ is obtained from $\perp$ by the transposition construction.
	\end{enumerate}
\end{lemma}

\begin{proof}
	By \ref{def:psp:injective}, the hyperplanes $\pi(P)$, $P \in \cA_{\ne}$, are distinct, and $\pi(P) \setminus P^\perp \subseteq \cX \cup \cA_{\ne}$.
	Applying Lemma~\thmref{lem:packing} with $U = V$ and $\cP = \cX \cup \cA_{\ne}$ gives \eqref{eq:deviation}.

	First, suppose that there are deviations $P,Q$ with different unordered pairs.
	If the pairs have one common member, write them as $\{H_1,H_2\}$ and $\{H_1,H_3\}$.
	Their two symmetric differences have union consisting precisely of the points in exactly one or two of the three hyperplanes.
	Its cardinality is
	\[
		\sum_{i = 1}^{3} \#H_i - \sum_{1 \leq i < j \leq 3} \#(H_i \cap H_j) = 3q^{n-2}.
	\]
	If the pairs are disjoint, split each symmetric difference into the two sets of the form $H_i \setminus H_j$.
	As in the proof of Lemma~\thmref{lem:packing}, the intersection of two such sets with different first hyperplanes has at most $q^{n-3}$ points.
	Hence, $\#(\Delta_P \cap \Delta_Q) \leq 4q^{n-3}$, and $\#(\Delta_P \cup \Delta_Q) \geq (4-4/q)q^{n-2}$.
	As $\Delta_P, \Delta_Q \subseteq \cX \cup \cA_{\ne}$, this proves Part~\ref{lem:deviation:different}.

	Otherwise, all deviations have the same pair $\{H_1,H_2\}$, and there are at most two of them by injectivity of $\perp$.
	Each deviation belongs to both hyperplanes, so $H_1 \symdiff H_2 \subseteq \cX$ and $x \geq 2q^{n-2}$.
	If $x = 2q^{n-2}$, then $\cX = H_1 \symdiff H_2$.
	If $P$ is a deviation, the point $Q$ with $Q^\perp = \pi(P)$ is distinct from $P$ and lies in $H_1 \cap H_2$ by alternation, reciprocity of $\perp$, and \ref{def:psp:selfpolar}.
	So $Q \in \cA$, and, if $P$ were the only deviation, $\pi(Q) = Q^\perp = \pi(P)$ would violate \ref{def:psp:injective}.
	Thus, there are two deviations, which exchange their polar hyperplanes.
	By \ref{def:psp:selfpolar}, they are orthogonal with respect to $\perp$, so this is precisely the transposition construction.
\end{proof}

\begin{corollary}\label{cor:stable}
	Let $q \geq 3$, $x \leq 2q^{n-2}$, and put $\kappa_3 = 8$ and $\kappa_q = 3(q-1)$ for $q \geq 4$.
	If a symplectic polarity $\perp$ agrees with $\pi$ at more than $\qn{n-1}+\kappa_q$ points of $\cA$, then $\perp$ is an extension or $x = 2q^{n-2}$ and $(\cA,\pi)$ is obtained from $\perp$ by the transposition construction.
\end{corollary}

\begin{proof}
	Put $\eta = \min\{1,2-4/q\}$, so $\kappa_q = (q-1)(1+2/\eta)$.
	The hypothesis gives $q^{n-1}-s > \kappa_q$.
	If $e \geq \eta q^{n-2}$, then $s = x+e \leq (1+2/\eta)e$, and \eqref{eq:deviation} gives $q^{n-1}-s \leq \kappa_q$, a contradiction.
	So $s < (2+\eta)q^{n-2}$, and the assertion follows from Lemma~\thmref{lem:deviation}.
\end{proof}

\section{The binary case}
\label{sec:binary}

Over $\F_2$, a hyperplane determines its nonzero defining linear form uniquely, and reciprocity of incidences implies symmetry of the evaluations.
Thus, the binary extension problem reduces to a linear algebra observation, which will also serve as the starting point for the reconstruction for $q \geq 3$.

\begin{lemma}\label{lem:normalized}
	Let $U$ be an $m$-dimensional vector space over $\F_q$, let $X \subseteq U$ span $U$, and, for each $u \in X$, let $\varphi_u \in U^*$.
	Suppose that
	\[
		\varphi_u(u) = 0 \qquad\text{and}\qquad \varphi_u(v) = -\varphi_v(u)
	\]
	for all $u,v \in X$.
	Then there is a unique alternating form $f$ on $U$ with $f(u,\cdot) = \varphi_u$ for all $u \in X$.
	If $f$ has rank $r$, the nonzero forms among the $\varphi_u$ have at most $\qn{r}$ distinct kernels.
	In particular, if $m \geq 2$ is even and this number exceeds $\qn{m-2}$, then $f$ is nondegenerate.
\end{lemma}

\begin{proof}
	Choose a basis $u_1,\ldots,u_m$ of $U$ in $X$ and define the bilinear form $f$ by $f(u_i,\cdot) = \varphi_{u_i}$.
	By hypothesis, its matrix with respect to the basis is skew-symmetric with zero diagonal.
	So it is alternating, also in characteristic $2$.
	For $u \in X$, the linear forms $\varphi_u$ and $f(u,\cdot)$ agree on the basis, since
	\[
		\varphi_u(u_i) = -\varphi_{u_i}(u) = -f(u_i,u) = f(u,u_i).
	\]
	This proves existence, and uniqueness follows from the basis construction.

	If $f$ has rank $r$, the image of the linear map $u \mapsto f(u,\cdot)$ from $U$ to $U^*$ has dimension $r$.
	Two nonzero forms have the same kernel if and only if they are proportional, so the nonzero forms in this image have exactly $\qn{r}$ distinct kernels.
	In particular, the number of distinct kernels of the nonzero $\varphi_u$ is at most $\qn{r}$.
	As $r$ is even, $r \leq m-2$ if $m$ is even and $f$ is degenerate.
\end{proof}

\begin{theorem}\label{thm:binary}
	Let $q = 2$, and let $(\cA,\pi)$ be a partial symplectic polarity such that $\cA$ spans $V$.
	Then there is a unique alternating form $f$ with $P^\perp = \pi(P)$ for all $P \in \cA$, where $\perp$ is taken with respect to $f$.
	If $x < 3 \cdot 2^{n-2}$, then $f$ is nondegenerate.
	In particular, $\tau_2(n) = 2^{n-1}$.
\end{theorem}

\begin{proof}
	Let $X = \{u \in V \setminus \{0\} : \langle u \rangle \in \cA\}$, which spans $V$.
	Over $\F_2$, each point contains a unique nonzero vector, and, for $u \in X$, the hyperplane $\pi(\langle u \rangle)$ is the kernel of a unique nonzero linear form $\varphi_u$.
	By \ref{def:psp:selfpolar} and~\ref{def:psp:symmetric}, we have $\varphi_u(u) = 0$ and $\varphi_u(v) = \varphi_v(u)$ for $u,v \in X$.
	Lemma~\thmref{lem:normalized} gives the unique alternating form $f$ with the required kernels, since, over $\F_2$, these kernels determine the nonzero forms.
	By \ref{def:psp:injective}, the number of these kernels is $\#\cA$, so $f$ is nondegenerate if $\#\cA > \qn{n-2}$, that is, if $x < 3 \cdot 2^{n-2}$.
	If $x < 2^{n-1}$, the set $\cA$ spans $V$, since the complement of any hyperplane has $2^{n-1}$ points.
	Hence, every partial symplectic polarity with fewer than $2^{n-1}$ holes extends, and Proposition~\thmref{prop:swap} gives the equality.
\end{proof}

For $n = 6$, the construction of the alternating form and the corresponding rank bound already occur in \cite[Lem.~5.3]{Kurz-2026-arXiv:2611.30333} in the study of binary hyperplane sections.

At the threshold, the domain may cease to span $V$.
On a hyperplane domain, the restrictions of the defining linear forms to that hyperplane already give an alternating form; the remaining freedom lies in the evaluations at a complementary vector.

\begin{proposition}\label{prop:binary-boundary}
	Let $q = 2$ and $x = 2^{n-1}$.
	If $(\cA,\pi)$ has no extension, then $\cA$ is the point set of a hyperplane $H$.
	For such a domain $H$, the partial symplectic polarities admit the following description.
	Identify every point with its nonzero vector, choose $v \in V \setminus H$, and, for $u \in H \setminus \{0\}$, let $\varphi_u$ be the unique nonzero linear form with kernel $\pi(\langle u \rangle)$.
	Put $\varphi_0 = 0$.

	There is an alternating form $g$ on $H$ with radical $\langle r \rangle$ of dimension $1$ and a function $\lambda \colon H \to \F_2$ with $\lambda(0) = 0$ such that
	\[
		\begin{aligned}
			\lambda(u+r) &= \lambda(u)+1 &&\text{for all } u \in H,\\
			\varphi_u(w+av) &= g(u,w)+a \lambda(u) &&\text{for all } u,w \in H \text{ and } a \in \F_2.
		\end{aligned}
	\]
	Conversely, every such pair $(g,\lambda)$ defines a partial symplectic polarity on $H$ by assigning $\ker(\varphi_u)$ to $\langle u\rangle$ for $u \in H \setminus \{0\}$.
	It extends to a symplectic polarity of $V$ if and only if $\lambda$ is linear.
\end{proposition}

\begin{proof}
	If $\cA$ spans $V$, Theorem~\thmref{thm:binary} gives an extension.
	Otherwise, $\cA$ is contained in a hyperplane and $\#\cA = \qn{n-1}$, so it is exactly that hyperplane.

	The restrictions $\varphi_u|_H$ satisfy $\varphi_u(u) = 0$ and $\varphi_u(w) = \varphi_w(u)$ for $u,w \in H$.
	Lemma~\thmref{lem:normalized}, applied to the forms $\varphi_u|_H$ for $u \in H$, gives an alternating form $g$ on $H$ with $g(u,\cdot) = \varphi_u|_H$.
	Since $\dim(H) = n-1$ is odd, $g$ has a nonzero radical.
	For every nonzero vector $u$ in the radical, $\varphi_u$ is the unique nonzero form vanishing on $H$.
	By \ref{def:psp:injective}, the radical has dimension exactly $1$, say $\langle r\rangle$.
	Put $\lambda(u) = \varphi_u(v)$, so $\lambda(0) = 0$ and $\lambda(r) = 1$.
	The restrictions of $\varphi_u$ and $\varphi_{u+r}$ to $H$ coincide; for $u \notin \{0,r\}$, injectivity gives $\lambda(u+r) = \lambda(u)+1$.

	Conversely, for given $(g,\lambda)$ as in the statement, define $\varphi_u$ by the displayed formula.
	For $u \neq 0$, the form $\varphi_u$ is nonzero, since $g(u,\cdot) \neq 0$ unless $u = r$, and $\lambda(r) = 1$.
	For distinct nonzero vectors $u,w \in H$, the restrictions of $\varphi_u$ and $\varphi_w$ to $H$ differ unless $u-w = r$, in which case their values at $v$ differ.
	This gives \ref{def:psp:injective}, and \ref{def:psp:selfpolar} and \ref{def:psp:symmetric} follow from alternation of $g$.
	If an extension exists, the nonzero forms $\varphi_u$ are its evaluations at $u$, since the field is binary, and hence $\lambda$ is linear.
	Conversely, if $\lambda$ is linear, extend $g$ to an alternating form $f$ on $V$ by $f(u,v) = \lambda(u)$ for $u \in H$.
	If $w+av$ lies in its radical, evaluating at $r$ gives $a = 0$, evaluating on $H$ then gives $w \in \langle r\rangle$, and evaluating at $v$ gives $w = 0$.
	So $f$ is nondegenerate.
\end{proof}

Fix a linear functional $\lambda_0$ on $H$ with $\lambda_0(r) = 1$.
Then $\lambda-\lambda_0$ is constant on the cosets of $\langle r\rangle$ and vanishes on $\langle r\rangle$.
Thus, relative to $\lambda_0$, every admissible $\lambda$ is obtained by changing the two values on each of an arbitrary collection of nonzero cosets.
This exchanges the two polar hyperplanes on each selected coset.
The resulting partial symplectic polarity extends if and only if the function induced by $\lambda-\lambda_0$ on $H/\langle r\rangle$ is linear.
A single exchange is an instance of the transposition construction: The two points of a nonzero coset are orthogonal with respect to the extension defined by $\lambda_0$, and their two polar hyperplanes have the same trace on $H$, so their symmetric difference is the complement of $H$.
Conversely, in any example with domain $H$ obtained by the transposition construction, the two exchanged linear forms have the same restriction to $H$, so the two points form a nonzero coset of $\langle r\rangle$.

For $n = 4$, the quotient $H/\langle r\rangle$ has dimension $2$.
A function from this quotient to $\F_2$ vanishing at $0$ is linear if and only if the sum of its values on the three nonzero vectors is zero.
If it is nonlinear, it is the characteristic function of either one or three nonzero vectors, and, by adding a linear function, we can always arrange that it is the characteristic function of just one.
So every non-extendable example with $2q^{n-2}$ holes arises from the transposition construction, also for $(n,q) = (4,2)$.
For $n \geq 6$, changing the values on exactly two nonzero cosets gives a non-extendable example not arising from the transposition construction: A nonzero linear function of the quotient has weight $2^{n-3} > 2$, and the parity of the weight is unchanged under addition of a linear function, so no change of the linear choice $\lambda_0$ can reduce these two exchanges to a single one.
We do not attempt a classification of these examples up to isomorphism.

\section{Normalization on lines}
\label{sec:lines}

Over larger fields, reciprocity only relates the vanishing of the evaluations of the defining linear forms, not their actual values.
A reference point allows us to normalize the forms of points outside its assigned hyperplane.
Along a line through the reference point, forms whose kernels have the same intersection with this hyperplane then depend affinely on the line parameter.
When comparing the two evaluations in the reciprocity condition, if the differences of the two line parameters omit at most one field element, the two potential zeros must coincide.
In particular, classes of size more than $q/2$ give the compatibility required for Lemma~\thmref{lem:normalized}.

Let $(\cA,\pi)$ be a partial symplectic polarity and fix $P \in \cA$.
Put $H = \pi(P)$ and $y = x_H$.
Choose $v_0 \in P \setminus \{0\}$ and a linear form $\varphi_{v_0}$ with $\ker(\varphi_{v_0}) = H$.
The points outside $H$ have unique representatives $u$ with $\varphi_{v_0}(u) = 1$.
These vectors form an affine space of dimension $n-1$, partitioned into $q^{n-2}$ affine lines in the direction of $v_0$.
Choose an origin on each affine line, so that the points of a line with origin $u$ have the representatives $u+tv_0$ with $t \in \F_q$.
The affine lines are precisely the sets of points outside $H$ of the projective lines through $P$ not contained in $H$.

For the representative $u$ of a point $Q \in \cA \setminus H$, let $\varphi_u$ be the unique linear form with $\ker(\varphi_u) = \pi(Q)$ and $\varphi_u(v_0) = -1$.
Such a normalization is possible by \ref{def:psp:symmetric}, since $Q \notin \pi(P)$.
On each affine line $\ell$ in the direction of $v_0$, partition $\cA \cap \ell$ into classes, where two points $Q,Q'$ of $\cA \cap \ell$ belong to the same class if and only if $\pi(Q) \cap H = \pi(Q') \cap H$.
Index the classes by $i$, and denote the chosen origin of the affine line containing class $i$ by $u_i$.
The parameter set of class $i$ consists of the $t \in \F_q$ for which $\langle u_i+tv_0\rangle$ belongs to class $i$.

\begin{lemma}\label{lem:line}\thmheadernewline
	\begin{enumerate}[(a)]
		\item\label{lem:line:class}
			For each class $i$, there is a unique linear form $\psi_i$ such that
			\[
				\varphi_{u_i+tv_0} = \psi_i+t\varphi_{v_0}
			\]
			for every $t$ in the parameter set of class $i$.
			Moreover, $\psi_i(u_i) = 0$ and $\psi_i(v_0) = -1$.
		\item\label{lem:line:compatibility}
			Let $I,J \subseteq \F_q$ be the parameter sets of two not necessarily distinct classes $i$ and $j$, respectively.
			If $\#(J-I) \geq q-1$, where $J-I = \{t'-t : t \in I,\ t' \in J\}$, then
			\[
				\varphi_u(v) = -\varphi_v(u)
			\]
			for the representatives $u,v$ of any two points in the respective classes.
	\end{enumerate}
\end{lemma}

\begin{proof}
	For Part~\ref{lem:line:class}, the restrictions to $H$ of the normalized forms from a class coincide, since they have the same kernel in $H$ and the same value $-1$ at $v_0$.
	So their differences are multiples of $\varphi_{v_0}$.
	For $t$ in the parameter set of class $i$, put $u = u_i+tv_0$.
	By \ref{def:psp:selfpolar}, $\varphi_u(u_i) = t$, so $\varphi_u-t\varphi_{v_0}$ is independent of $t$ and has the claimed values.

	For Part~\ref{lem:line:compatibility}, write $u = u_i+tv_0$ and $v = u_j+t'v_0$ for $t \in I$, $t' \in J$.
	By Part~\ref{lem:line:class},
	\[
		\varphi_u(v) = \psi_i(u_j)+t-t' \qquad\text{and}\qquad \varphi_v(u) = \psi_j(u_i)+t'-t.
	\]
	As functions of $t'-t$, these expressions have zeros $\psi_i(u_j)$ and $-\psi_j(u_i)$, respectively.
	If the zeros differed, both would have to be absent from $J-I$ by \ref{def:psp:symmetric}.
	By hypothesis, $J-I$ omits at most one value of $\F_q$, so $\psi_i(u_j) = -\psi_j(u_i)$.
	This gives the asserted equality.
	Within one class, it also follows directly from $\psi_i(u_i) = 0$.
\end{proof}

Call a class \emph{large} if its cardinality exceeds $q/2$, and write $\cC$ for the set of points in the large classes, $c = \#\cC$ and $W = \langle P,\cC\rangle$.
There is at most one large class on each affine line.
For the parameter sets $I,J$ of two large classes, we have $J-I = \F_q$, since $J$ meets every translate of $I$.
For $q = 3,4$, a large class has size at least $q-1$, so $\#(J-I) \geq \#I \geq q-1$ whenever $I$ is the parameter set of a large class and $J$ that of any class.

\begin{lemma}\label{lem:form}
	Let $X$ consist of $v_0$ and the representatives of the points of $\cC$, so that $\langle X \rangle = W$.
	Suppose that $W = V$, or that $W$ is a hyperplane, $q \in \{3,4\}$ and $x-y < (q-1)q^{n-2}$.
	Then there is a unique alternating form $f$ on $V$ such that, for all $u \in X$,
	\[
		f(u,\cdot) = \varphi_u.
	\]
	If $c+1 > \qn{n-2}$, it is nondegenerate.
	For $q \in \{3,4\}$ and every representative $u$ of a point of $\cA \setminus H$, we also have
	\begin{equation}\label{eq:row-on-W}
		\varphi_u|_W = f(u,\cdot)|_W.
	\end{equation}
	For these values of $q$, the equality $\varphi_u = f(u,\cdot)$ holds for the representatives of all points of $\cA \setminus H$ if $W = V$, and of all points of $\cA \setminus (H \cup W)$ if $W$ is a hyperplane.
\end{lemma}

\begin{proof}
	By Lemma~\thmref{lem:line}, the forms indexed by representatives of points of $\cC$ satisfy $\varphi_u(w) = -\varphi_w(u)$.
	By the normalization, this equality also holds if one of $u,w$ is $v_0$.
	Furthermore, $\varphi_u(u) = 0$ for all $u \in X$ by \ref{def:psp:selfpolar}.
	If $W = V$, apply Lemma~\thmref{lem:normalized}.
	Otherwise, there are $(q-1)q^{n-2}$ points outside $H \cup W$, so, by the hypothesis, there is a point in $\cA \setminus (H \cup W)$ with representative $v$.
	As $q \in \{3,4\}$, Lemma~\thmref{lem:line}\ref{lem:line:compatibility} gives compatibility of $\varphi_v$ with the forms of all large classes, and the normalization gives compatibility with $\varphi_{v_0}$.
	Thus, we can adjoin $v$ to $X$ and apply Lemma~\thmref{lem:normalized} to this spanning set, using $\varphi_v(v) = 0$.
	For uniqueness from the forms on $X$ alone, the difference of any two such alternating forms has $W$ in its radical, hence induces an alternating form on $V/W$ of dimension at most $1$, and so vanishes.
	The claim on nondegeneracy follows from the rank bound in Lemma~\thmref{lem:normalized}, since the $c+1$ nonzero forms indexed by $X$ have distinct kernels by \ref{def:psp:injective}.

	For $q \in \{3,4\}$ and the representative $u$ of a point of $\cA \setminus H$, compatibility with the forms indexed by $X$ yields \eqref{eq:row-on-W}, since, for $w \in X$, we have $\varphi_u(w) = -\varphi_w(u) = -f(w,u) = f(u,w)$, and $X$ spans $W$.
	If $W = V$, there is nothing to show.
	Otherwise, for $u \notin W$, the forms in \eqref{eq:row-on-W} also agree at $u$, as they both vanish there, and hence agree on $V = W+\langle u \rangle$.
\end{proof}

A $d$-subspace containing $P$ and not contained in $H$ contains $q^{d-2}$ of the affine lines and has $q^{d-1}$ points outside $H$.
Consequently, $c > q^{n-2}$ implies $W = V$, and $c > q^{n-3}$ implies $\dim(W) \geq n-1$.

It remains to estimate $c$.
Different hyperplanes of $H$ may have the same trace (intersection) on $\cA \cap H$, allowing more than one class on a single affine line.

\begin{lemma}\label{lem:classes}
	Let $y < q^{n-2}$, let $h$ be the number of hyperplanes of $H$ whose trace on $\cA \cap H$ is shared by another hyperplane of $H$, and put $k = \lceil q/2\rceil$.
	Then
	\begin{align}
		h &\leq \frac{(q-1)y}{q^{n-2}-y}, \label{eq:b}\\
		c &\geq q^{n-1} - \frac{q}{k}(x-y) - qh. \label{eq:D}
	\end{align}
\end{lemma}

\begin{proof}
	The common trace of two distinct hyperplanes of $H$ cannot span either hyperplane.
	So \eqref{eq:b} follows from Lemma~\thmref{lem:packing} in $H$.

	Let $Q,Q'$ be points of $\cA$ on the same affine line in the direction of $v_0$.
	For every $R \in \cA \cap H$, we have $P \in \pi(R)$, so $\pi(R)$ contains either both $Q,Q'$ or neither.
	By \ref{def:psp:symmetric}, this gives $R \in \pi(Q)$ if and only if $R \in \pi(Q')$.
	Consequently, if an affine line contains more than one class, every intersection $\pi(Q) \cap H$ for $Q$ in one of these classes is among the $h$ hyperplanes counted above.
	Each such hyperplane is in precisely $q$ hyperplanes of $V$ other than $H$, so, by \ref{def:psp:injective}, at most $qh$ points of $\cA$ lie on affine lines with more than one class.

	Each affine line having just one class which is not large contains at most $q-k$ points of $\cA$ and at least $k$ holes.
	Thus, the total number of these points is at most $(q-k)(x-y)/k$.
	Subtracting the two upper bounds from the $q^{n-1}-x+y$ points of $\cA$ outside $H$ gives \eqref{eq:D}.
\end{proof}

\begin{remark}\label{rem:general-criterion}
	Lemmas~\thmref{lem:form} and~\thmref{lem:classes} give a criterion for the existence of a symplectic polarity agreeing with $\pi$ at many points, without an a priori restriction to the extremal hole count.
	To verify the hypotheses of Lemma~\thmref{lem:form}, one may use the actual value of $c$, or a lower bound from \eqref{eq:D}, and choose $P$ by Fact~\thmref{fct:variance}.
	For the set $\cA_{=}$ of agreement points of such a polarity, if $\#\cA_{=} > \qn{n-1}$, then $s = \qn{n}-\#\cA_{=} < q^{n-1}$ and \eqref{eq:deviation} yields
	\begin{equation}\label{eq:near-extension}
		e \leq \frac{(q-1)(\qn{n}-\#\cA_{=})}{\#\cA_{=}-\qn{n-1}}.
	\end{equation}
	This will be useful in the application, where $x$ can be much larger than $2q^{n-2}$.
\end{remark}

\section{Proof of the extension theorem}
\label{sec:proofs}

We first reduce the proof of Theorem~\thmref{thm:exact} for $q \geq 3$ to $x = 2q^{n-2}$.
Suppose that $x < 2q^{n-2}$ and restrict $\pi$ to a domain of size $\qn{n}-2q^{n-2}$.
If the assertion holds at the boundary, this restriction agrees with some symplectic polarity $\perp$ on at least $\qn{n}-2q^{n-2}-2$ points.
On the original domain, with the notation of Lemma~\thmref{lem:deviation}, we therefore have $s \leq 2q^{n-2}+2 < 8q^{n-2}/3$, using $q^{n-2} \geq 9$.
Thus, Part~\ref{lem:deviation:different} of that lemma is impossible.
If there is any deviation, Part~\ref{lem:deviation:one} gives $x \geq 2q^{n-2}$, a contradiction.
Uniqueness follows from Corollary~\thmref{cor:uniqueness}.

Throughout the remainder of this section, let $q \geq 3$ and $x = 2q^{n-2}$.

The choice of the reference point balances two effects: holes on its assigned hyperplane can make different hyperplane intersections indistinguishable on the remaining points, whereas holes outside it reduce the sizes of the classes.
By Fact~\thmref{fct:variance}, applied to the $\qn{n}-x$ distinct assigned hyperplanes, we can choose $P \in \cA$ so that $y = x_H$, with $H = \pi(P)$, satisfies the first inequality below.
Using $q\qn{n-1} = \qn{n}-1$, we also have the second estimate:
\begin{equation}\label{eq:choose-P}
	\abs{y - \frac{x\qn{n-1}}{\qn{n}}} \leq \sqrt{\frac{q^{n-2}x}{\qn{n}}}
	\qquad\text{and}\qquad
	0 < \frac{x}{q}-\frac{x\qn{n-1}}{\qn{n}} = \frac{x}{q\qn{n}} < \frac{1}{q}.
\end{equation}
Use the notation $h,c,W$ of Section~\ref{sec:lines}.

\subsection{The case \texorpdfstring{$q \geq 5$}{q at least 5}}

In this range, the counting estimates suffice to ensure that the large classes, together with the reference point, span $V$ and yield enough agreement points to apply Corollary~\thmref{cor:stable}.

First, suppose that $q \geq 7$.
By \eqref{eq:choose-P}, $y \leq 2q^{n-3}+\sqrt{2q^{n-3}} < q^{n-2}/2$, since $q^{n-2} \geq q^2$ and $2/7+\sqrt{2/7^3} < 1/2$.
Hence, $h \leq q-1$ by \eqref{eq:b}, and \eqref{eq:D} gives
\[
	c \geq (q-4)q^{n-2}-q(q-1) > (q-5)q^{n-2} \geq 2q^{n-2}.
\]
So $W = V$ and $c + 1 > \qn{n-2}$, and, by Lemma~\thmref{lem:form}, there is a symplectic polarity with at least $c+1$ agreement points.
For $q \geq 7$, we have $\qn{n-1} < 7q^{n-2}/6$, and hence
\[
	c+1-\qn{n-1} > \Bigl(q-5-\frac{7}{6}\Bigr)q^{n-2} \geq \frac{5q^{n-2}}{6} \geq \frac{5q^2}{6} > 3(q-1).
\]
Corollary~\thmref{cor:stable} proves the assertion.

It remains to consider $q = 5$.
For $n = 4$, \eqref{eq:choose-P} gives $8 \leq y \leq 12$.
For $n \geq 6$, we have $q^{n-2} \geq 625$, so \eqref{eq:choose-P} gives $y < 2q^{n-2}/5+\sqrt{2q^{n-2}/5} < q^{n-2}/2$.
In both cases, $y \leq q^{n-2}/2$, and, using $k = 3$ in Lemma~\thmref{lem:classes}, we get
\begin{equation}\label{eq:D5}
	c \geq \frac{5}{3}q^{n-2} + \frac{5}{3}y - \frac{20y}{q^{n-2}-y}.
\end{equation}
For $n \geq 6$, the right-hand side of \eqref{eq:D5} is at least $5q^{n-2}/3$.
For $n = 4$, it is a concave function of $y$ on $[8,12]$, and, at both endpoints, it is greater than $43$.
Hence, $c \geq 44$ for $n = 4$.
In particular, $c > q^{n-2} > \qn{n-2}$, and also $c+1 > \qn{n-1}+12$, using $\qn{n-1} = (5q^{n-2}-1)/4$.
Now apply Lemma~\thmref{lem:form} and Corollary~\thmref{cor:stable}.

\subsection{The case \texorpdfstring{$q = 4$}{q=4}}

Here, the large classes, together with the reference point, may span only a hyperplane.
The additional compatibility provided by Lemma~\thmref{lem:form} in this case allows us to recover agreement also at points outside that hyperplane and $H$.

Suppose first that $n \geq 6$, so $q^{n-2} \geq 256$.
By \eqref{eq:choose-P} and $\sqrt{q^{n-2}/2}+1/4 < q^{n-2}/6$, we have $q^{n-2}/3 \leq y \leq 2q^{n-2}/3$.
Applying Lemma~\thmref{lem:classes} with $k = 2$, we obtain
\[
	c \geq 2y-\frac{12y}{q^{n-2}-y} \geq \frac{2}{3}q^{n-2}-24 > \frac{q^{n-2}}{2}.
\]
In particular, $\dim(W) \geq n-1$ and $c+1 > \qn{n-2}$.

For $n = 4$, we need a slightly more precise bound on $h$.

\begin{lemma}\label{lem:small-plane}
	Let $n = 4$.
	If $y < \min\{3q,4q-4\}$, then the number $h$ of lines of $H$ having the same trace on $\cA \cap H$ as another line is at most $2$.
	If $y < 2q$, then $h = 0$.
\end{lemma}

\begin{proof}
	Two distinct lines with the same trace have either the empty trace or their point of intersection as trace.
	So the union of two such lines contains at least $2q$ holes.
	Three lines with the same trace either have a common point of $\cA$, contributing $3q$ holes, or have empty trace, in which case their union has at least $3(q+1)-3 = 3q$ holes.
	Finally, consider two pairs of lines with no line in common, each pair sharing a trace.
	The two unions of lines have at most four common points and hence contain at least $4q-4$ holes in total.
	If $h > 2$, there is either a class of at least three lines sharing their trace, or two pairs as above.
	This proves the first assertion.
\end{proof}

For $q = 4$ and $n = 4$, \eqref{eq:choose-P} gives $6 \leq y \leq 10$.
By Lemma~\thmref{lem:small-plane}, $h = 0$ if $y < 8$, and otherwise $h \leq 2$.
Thus, $c \geq 2y-4h \geq 8 > q^{n-2}/4$, and $c+1 > \qn{2}$.

In both dimensions, Lemma~\thmref{lem:form} applies, since $x-y < 3q^{n-2}$, and gives a symplectic polarity $\perp$.
If $W = V$, it agrees with $\pi$ at $P$ and all $2q^{n-2}+y$ points of $\cA$ outside $H$.
If $W$ is a hyperplane, it agrees at $P$, at the $c$ points of $\cC$, and at the points of $\cA$ outside $H \cup W$, of which there are at least $q^{n-2}+y$.
For $n \geq 6$, in either case, the number of agreement points is more than $11q^{n-2}/6$, which exceeds $\qn{n-1}+9$.
For $n = 4$ and $W = V$, it is at least $39 > \qn{n-1}+9 = 30$.
For $n = 4$ and $W$ a hyperplane, $1+c+q^{n-2}+y \geq 17+3y-4h$, which is at least $35$ for $y < 8$ and at least $33$ otherwise.
Corollary~\thmref{cor:stable} completes the proof for $q = 4$.

\subsection{The case \texorpdfstring{$q = 3$}{q=3}}

In the ternary case, even with the additional compatibility of the large classes, numerical stability estimates alone need not suffice.
If the two hyperplanes of a deviation have the same intersection with a fixed hyperplane, their symmetric difference occupies two of the three parallel affine hyperplanes in its complement.
All agreement points there must therefore lie in the third, a particularly strong geometric restriction.

\begin{lemma}\label{lem:ternary-hyperplane}
	Let $q = 3$ and $x = 2q^{n-2}$, and let $\perp$ be a symplectic polarity of $\PG(V)$.
	If there is a hyperplane $W$ with
	\[
		\pi(Q) \cap W = Q^\perp \cap W
	\]
	for all $Q \in \cA$, then $\perp$ is an extension or $(\cA,\pi)$ is obtained from $\perp$ by the transposition construction.
\end{lemma}

\begin{proof}
	Every point $Q \in \cA$ outside $W$ is an agreement point, since both hyperplanes contain $Q$ and have the same intersection with $W$.
	If there is no deviation, we are done.
	For a deviation $Q \in \cA \cap W$, the distinct hyperplanes $\pi(Q)$ and $Q^\perp$ meet $W$ in a common $(n-2)$-subspace $U$, so outside $W$ they are two parallel affine hyperplanes.
	All points of $\cA$ outside $W$ are agreement points and hence lie in the third affine hyperplane of this parallel class.
	Since there are $3q^{n-2}$ points outside $W$ and $2q^{n-2}$ holes in total, this third affine hyperplane is exactly $\cA \setminus W$.
	In particular, its direction $U$ is independent of the deviation.
	For every deviation $Q$, we therefore have $U \leq Q^\perp$.
	As there are $4$ hyperplanes through $U$, we get $e \leq 4 < 2q^{n-2}/3$, using $q^{n-2} \geq 9$.
	Apply Lemma~\thmref{lem:deviation}, since $s < 8q^{n-2}/3$.
\end{proof}

The hypothesis of Lemma~\thmref{lem:ternary-hyperplane} can be verified by means of the large classes.

\begin{lemma}\label{lem:trace}
	Suppose that $q \in \{3,4\}$, that $W$ is a hyperplane, and that Lemma~\thmref{lem:form} gives a symplectic polarity $\perp$.
	Let $\cC^+$ be the union of the affine lines of $W \setminus H$ in the direction of $P$ which contain a point of $\cC$.
	If $\#\cC^+ > (1-1/q)q^{n-2}$, then $\pi(Q) \cap W = Q^\perp \cap W$ for all $Q \in \cA$.
\end{lemma}

\begin{proof}
	For $Q \in \cA \setminus H$, the claim follows from \eqref{eq:row-on-W}.
	Let $Q \in \cA \cap H$.
	The hyperplanes $\pi(Q)$ and $Q^\perp$ both contain $P$, by \ref{def:psp:symmetric} and since $Q \in H = P^\perp$.
	They have the same trace on $\cC$, since, for $R \in \cC$, \ref{def:psp:symmetric} gives $R \in \pi(Q) \Leftrightarrow Q \in \pi(R) = R^\perp \Leftrightarrow R \in Q^\perp$.
	The affine chart $W \setminus H$ has $q^{n-2}$ points.
	The intersection of a hyperplane with this chart is empty, the whole chart, or an affine hyperplane of the chart, and, for a hyperplane containing $P$, it is a union of affine lines in the direction of $P$.
	So the intersections of $\pi(Q)$ and $Q^\perp$ with the chart agree on $\cC^+$.
	Any two distinct sets of the above form have symmetric difference of size at least $q^{n-3}$: an affine hyperplane has $q^{n-3}$ points, distinct parallel affine hyperplanes are disjoint, and two nonparallel affine hyperplanes meet in $q^{n-4}$ points, giving a symmetric difference of size $2q^{n-3}-2q^{n-4} \geq q^{n-3}$.
	The cases involving the empty set or the whole chart follow from the sizes of these sets.
	As fewer than $q^{n-3}$ points of the chart are outside $\cC^+$, the two intersections coincide.
	This determines the intersections with $W$: a proper affine hyperplane spans its projective completion, an empty intersection corresponds to $W \cap H$, and the whole chart spans $W$.
\end{proof}

\inlineheading{The case $n \geq 6$}
In these dimensions, the lower bound on $c$ will suffice either to apply stability directly or to determine the intersections of all assigned hyperplanes with $W$.
Here, $q^{n-2} \geq 81$.
By \eqref{eq:choose-P}, using $\qn{n} = (9q^{n-2}-1)/2 > 4q^{n-2}$, we have
\[
	\frac{q^{n-2}}{2}+\frac{13}{2} < y \leq \frac{5q^{n-2}}{6}.
\]
For the lower bound, note that
\[
	y > \frac{2q^{n-2}}{3}-\sqrt{\frac{q^{n-2}}{2}}-\frac{1}{3}.
\]
We also have
\[
	\frac{q^{n-2}}{6}-\sqrt{\frac{q^{n-2}}{2}} \geq q^{n-2}\Bigl(\frac{1}{6}-\frac{1}{9\sqrt{2}}\Bigr) \geq \frac{81}{6}-\frac{9}{\sqrt{2}} > \frac{41}{6}.
\]
For the upper bound, use $\sqrt{q^{n-2}/2} < q^{n-2}/6$.
In particular, $q^{n-2}/2 \leq y \leq 5q^{n-2}/6$, and, by Lemma~\thmref{lem:classes}, we have
\[
	c \geq \frac{3}{2}y-\frac{6y}{q^{n-2}-y}.
\]
The right-hand side is concave on $[q^{n-2}/2,5q^{n-2}/6]$, and its endpoint values $3q^{n-2}/4-6$ and $5q^{n-2}/4-30$ both exceed $2q^{n-2}/3$.
Hence, $c > 2q^{n-2}/3$ and $\dim(W) \geq n-1$.
As $c+1 > \qn{n-2}$ and $2q^{n-2}-y < 2q^{n-2}$, Lemma~\thmref{lem:form} applies.

If $W = V$, the number of agreement points is at least $1+q^{n-2}+y$, and, using $\qn{n-1} = (3q^{n-2}-1)/2$, we have
\[
	1+q^{n-2}+y-\qn{n-1} = y-\frac{q^{n-2}}{2}+\frac{3}{2} > 8.
\]
So the assertion follows from Corollary~\thmref{cor:stable}.
If $W$ is a hyperplane, Lemma~\thmref{lem:trace}, applied with $\#\cC^+ \geq c > 2q^{n-2}/3$, and Lemma~\thmref{lem:ternary-hyperplane} prove the assertion.

\inlineheading{The case $n = 4$}
Here, \eqref{eq:choose-P} gives $4 \leq y \leq 7$.
If $y \leq 5$, we have $h = 0$, and otherwise $h \leq 2$, by Lemma~\thmref{lem:small-plane}.

First, we deal with the situation in which a symplectic polarity agrees with $\pi$ at $P$ and all points of $\cA$ outside $H$.
Passing to the affine plane of order $3$ obtained by factoring out the direction of $P$, we exploit the fact that the four points of the symmetric difference of two intersecting lines determine the pair of lines.

\begin{lemma}\label{lem:ternary-affine}
	Let $n = 4$, $q = 3$, $x = 18$, and suppose that a symplectic polarity $\perp$ agrees with $\pi$ at $P$ and at every point of $\cA$ outside $H = \pi(P)$.
	If $x_H \geq 4$, then $\perp$ is an extension or $(\cA,\pi)$ is obtained from $\perp$ by the transposition construction.
\end{lemma}

\begin{proof}
	If there are no deviations, we are done.
	Every deviation $Q$ is in $H$, so both $\pi(Q)$ and $Q^\perp$ contain $P$, and neither equals $H$ by injectivity of $\pi$ and $\perp$.
	Pass to the quotient of the affine space outside $H$ by the direction of $P$, which is an affine plane of order $3$.
	Its nine points correspond to the affine lines in the direction of $P$, each of size $3$.
	The projective planes through $P$ other than $H$ correspond bijectively to the lines of the quotient plane.
	As there are at most $18-4 = 14$ holes outside $H$, at most four quotient points correspond to affine lines consisting entirely of holes.

	For a deviation $Q$, the symmetric difference of the two corresponding quotient lines consists of such quotient points, since $\pi(Q) \symdiff Q^\perp$ avoids agreement points.
	If the lines are parallel, their symmetric difference has six points, which is impossible.
	Thus, they meet in a point and their symmetric difference has four points.
	These four points determine the unordered pair of lines:
	Choose affine coordinates in the quotient plane, and let $w$ be the vector representing the intersection of the two lines.
	The four points have the form $w+u,w-u,w+v,w-v$ with linearly independent $u,v$.
	Their sum in $\F_3^2$ is $4w = w$, so the intersection is determined, and the lines are obtained by joining it to the four points.
	Consequently, all deviations have the same unordered pair of assigned and polar hyperplanes, since every such pair has the same four quotient points in its symmetric difference.
	Part~\ref{lem:deviation:one} of Lemma~\thmref{lem:deviation} proves the assertion.
\end{proof}

There are nine affine lines in the direction of $P$, with a total of $9+y$ points of $\cA$.
We claim that there are at least two large classes.
Indeed, if $h = 0$, every affine line has at most one class, so, without a large class, it has at most one point of $\cA$.
With at most one large class, the total number of points of $\cA$ outside $H$ would be at most $9+2 < 9+y$.
If $h > 0$, then $y \geq 6$.
By the proof of Lemma~\thmref{lem:classes}, at most $qh \leq 6$ points of $\cA$ are on affine lines with more than one class, and each such line has at most two classes.
If a line without a large class contains more than one point of $\cA$, then it contains two, both counted among these six points.
Thus, at most three such lines contribute one extra point beyond one point per line.
If there were at most one large class, the total would be at most $9+3+2 = 14 < 9+y$.

In particular, $c \geq 4$, $\dim(W) \geq 3$ and $c+1 > \qn{2}$.
Lemma~\thmref{lem:form} gives a symplectic polarity $\perp$.
If $W = V$, apply Lemma~\thmref{lem:ternary-affine}.
From now on, suppose that $W$ is a plane and put $L = H \cap W$, a line through $P$.
Let $\cA'_{=} = \cA \setminus (H \cup W)$.
By Lemma~\thmref{lem:form}, all points of $\cA'_{=}$ are agreement points, and $\#\cA'_{=} \geq y$, since at most nine of the $9+y$ points outside $H$ are in $W$.

The chart $W \setminus H$ consists of three affine lines in the direction of $P$.
If each contains a large class, then $\#\cC^+ = q^{n-2} > 2q^{n-2}/3$ in Lemma~\thmref{lem:trace}, which gives $\pi(Q) \cap W = Q^\perp \cap W$ for all $Q \in \cA$, and Lemma~\thmref{lem:ternary-hyperplane} completes the proof.
Thus, we can assume that precisely two affine lines of the chart contain a large class.

Suppose that there is a deviation $Q$ outside $H$, which must be in $W \setminus H$.
By \eqref{eq:row-on-W}, the planes $\pi(Q),Q^\perp$ meet $W$ in the same line $L'$.
Since $P \notin \pi(Q)$, we have $L' \neq L$.
Outside $W$, the two planes are parallel affine planes in the direction of $L'$, and $\cA'_{=}$ is contained in the third plane of this parallel class.
This third plane meets $H \setminus W$ in an affine line, since their directions $L'$ and $L$ differ.
Thus, $\#\cA'_{=} \leq 9-3 = 6$.
If $y \geq 6$, this forces $y = 6$ and $\#\cA'_{=} = 6$, so all nine points of $W \setminus H$ are in $\cA$.
As there are at most two classes on any affine line, each of the three affine lines of the chart has a large class, a contradiction.
Hence, for $y \geq 6$, there are no deviations outside $H$, and we can use Lemma~\thmref{lem:ternary-affine}.

It remains to consider $4 \leq y \leq 5$, so $h = 0$.
All points of $\cA$ on the two affine lines with a large class are agreement points, and the third affine line of the chart contains at most one point of $\cA$.
No point $Q$ of $\cA \cap L$ can be a deviation:
For $Q = P$, this holds by construction.
For $Q \neq P$, both $\pi(Q)$ and $Q^\perp$ contain $L$.
If one of them equals $W$, so does the other by agreement on $\cC$, since $P$ and $\cC$ span $W$.
Neither plane is $H$ by injectivity of $\pi$ and $\perp$.
Hence, a deviation at $Q$ would give the two remaining planes through $L$ other than $H$ and $W$.
Together with $H$, these partition the points outside $W$.
But $\cA'_{=}$ avoids both planes and also $H$, contradicting $\#\cA'_{=} \geq y > 0$.

Finally, $L$ is totally isotropic, since $P \in L \leq H = P^\perp$, so $L^\perp = L$.
For $Q \in \cA \cap (H \setminus W)$, the polar $Q^\perp$ meets $W$ in a line through $P$ different from $L$, since $Q \notin L^\perp$.
It cannot equal $W$, since then it would contain $L$ as well.
Hence, $Q^\perp$ cuts out one of the three affine lines of $W \setminus H$.
If this affine line contains a large class, then $\pi(Q)$ contains it as well, since $\pi(Q)$ contains $P$ and agrees with $Q^\perp$ on $\cC$.
For the same reason, $\pi(Q)$ excludes the other affine line with a large class.
Thus, $\pi(Q) \cap W = Q^\perp \cap W$, and, since both planes contain $Q \notin W$, they coincide.
Only the points $Q$ for which $Q^\perp$ cuts out the third affine line can be deviations.
The projective completion of that affine line is a line through $P$ in $W$, and its polar is a line of $H$ containing at most three points outside $W$.
So there are at most three deviations in $H \setminus W$, at most one in $W \setminus H$, none on $L$, and none outside $H \cup W$.
Thus, $e \leq 4 < 2q^{n-2}/3$.
Lemma~\thmref{lem:deviation} completes the proof of Theorem~\thmref{thm:exact}.

\section{Application: \texorpdfstring{$\alpha$}{alpha}-points of \texorpdfstring{$q$}{q}-analogs of the Fano plane}
\label{sec:application}

For this section, let $V$ be a $7$-dimensional vector space over $\F_q$.
The geometry relevant to the application takes place in hyperplanes of the design, of vector dimension $6$, and in nondegenerate symplectic solids of vector dimension $4$.
We first collect the necessary facts about line spreads before relating them to the focal points of a hyperplane.

\subsection{Line spreads}

A line spread of $\PG(U)$ is a set of lines partitioning the point set of $U$.
A line spread $\cS$ of $\PG(U)$ with $\dim(U) = 6$ is called \emph{geometric} if, for any two distinct lines $L, L' \in \cS$, the solid $L + L'$ is partitioned by lines of $\cS$.
A Desarguesian line spread is obtained by regarding $U$ as a vector space over $\F_{q^2}$ and taking its $1$-dimensional subspaces over $\F_{q^2}$ as lines over $\F_q$.
It follows from \cite[Th.~2]{Barlotti-Cofman-1974-AmSUHamb40:231-241} that a line spread of $\PG(U)$ with $\dim(U) = 6$ is geometric if and only if it is Desarguesian; see \cite[Sec.~2.3]{Kiermaier-2022-DCC90[6]:1335-1345}.

We need two properties of line spreads in a symplectic solid: conditions under which two spreads of $W(q)$ must intersect, and a restriction on the number of hyperbolic lines in a line spread of $\PG(3,q)$.
The following intersection theorem is due to Bagchi and Narasimha Sastry \cite[Cor.~2]{Bagchi-Narasimha-1987-GeomDed22[2]:137-147} for even $q$ and to Ball \cite[Sec.~4]{Ball-2004-AdvGeom4[1]:1-7} for arbitrary $q$; see also \cite[Th.~1]{Ball-Govaerts-Storme-2006-DCC38[1]:131-145}.

\begin{fact}\label{fct:desarguesian-spread-intersection}
	Let $p$ be the characteristic of $\F_q$.
	If $\cS_1$ and $\cS_2$ are spreads of $W(q)$ and $\cS_1$ is Desarguesian, then $\#(\cS_1 \cap \cS_2) \equiv 1 \pmod p$.
	In particular, $\cS_1$ and $\cS_2$ have a common line.
\end{fact}

\begin{lemma}\label{lem:spread-parity}
	Let $\perp$ be a symplectic polarity of $\PG(3,q)$ and $\cS$ a line spread of $\PG(3,q)$.
	If $\cS$ contains at most $q+1$ hyperbolic lines, then they occur in mutually polar pairs.
	In particular, $\cS$ does not contain exactly one hyperbolic line.
\end{lemma}

\begin{proof}
	Let $L$ be a hyperbolic line of $\cS$.
	Then $L^\perp$ is a line disjoint from $L$.
	Let $P \in L^\perp$ and let $L'$ be the line of $\cS$ through $P$.
	If $L'$ were totally isotropic, we would have $L' \leq P^\perp = P+L$, so the lines $L'$ and $L$ of this plane would meet, a contradiction.
	So the $q+1$ points of $L^\perp$ are covered by hyperbolic spread lines other than $L$.
	If none of them equals $L^\perp$, each meets $L^\perp$ in at most one point, and there are at most $q$ of them.
	So $L^\perp \in \cS$, and it is hyperbolic.
	The assertion follows since $L \mapsto L^\perp$ is an involution without a fixed point on the hyperbolic lines.
\end{proof}

\begin{fact}\label{fct:two-spreads}
	Let $q$ be prime or even.
	Then any two spreads of $W(q)$ have a common line.
\end{fact}

\begin{proof}
	First, suppose that $q$ is prime.
	Then every spread of $W(q)$ is Desarguesian (regular) by \cite[Th.~8]{Ball-Govaerts-Storme-2006-DCC38[1]:131-145}, so the claim follows from Fact~\thmref{fct:desarguesian-spread-intersection}.

	Now suppose that $q$ is even.
	Then $W(q)$ is self-dual \cite[\nopp 3.2.1]{Payne-Thas-2009-FiniteGeneralizedQuadrangles2nd}, so it suffices to show that two ovoids of $W(q)$ meet.
	An ovoid $O$ is a set of points meeting every totally isotropic line in exactly one point, and hence $\#O = q^2+1$ by counting incidences with the totally isotropic lines.
	Let $L$ be a hyperbolic line and put $L' = L^\perp$.
	For $P \in L$ and $Q \in L'$, the line $P + Q$ is totally isotropic, and these $(q+1)^2$ lines cover every point outside $L \cup L'$ exactly once.
	Let $a = \#(O \cap L)$ and $b = \#(O \cap L')$.
	We have $ab = 0$, since each point of $L$ is joined to each point of $L'$ by a totally isotropic line.
	Among the $(q+1)^2$ joining lines, exactly $(a+b)(q+1)$ meet $O$ on $L \cup L'$, and each of the others contains a distinct point of $O$ outside $L \cup L'$.
	Thus, $q^2 + 1 = a + b + (q+1)^2 - (a+b)(q+1)$, giving $a + b = 2$.
	Hence, every hyperbolic line meets $O$ in $0$ or $2$ points, so $O$ is an ovoid of $\PG(3,q)$ whose tangent lines are exactly the totally isotropic lines.
	So two ovoids of $W(q)$ are ovoids of $\PG(3,q)$ with the same tangent lines, and then they have an odd number of common points by \cite[Th.~1.2]{Butler-2008-GeomDed135:157-165}.
\end{proof}

\subsection{Focal points and partial symplectic polarities}

Let $\cD$ be a $q$-analog of the Fano plane in $V$, that is, a $2$-$(7,3,1)_q$ subspace design.
For subspaces $U \leq W$, write $\cD|_U^W = \{B \in \cD : U \leq B \leq W\}$, and write $\cD|_U$ and $\cD|^W$ when the upper or lower restriction, respectively, is omitted.
For a point $P$, the derived design of $\cD$ in $P$ \cite{Kiermaier-Laue-2015-AiMoC9[1]:105-115} is the line spread $\Der_P(\cD) = \{B/P : B \in \cD|_P\}$ of $\PG(V/P)$, and $P$ is an \emph{$\alpha$-point} if $\Der_P(\cD)$ is geometric \cite[Secs.~2.2 and~2.3]{Kiermaier-2022-DCC90[6]:1335-1345}.
For a hyperplane $H$ of $V$, we use the following facts; see \cite[Sec.~2.2, beginning of Sec.~3, Lems.~3.2--3.4]{Kiermaier-2022-DCC90[6]:1335-1345}.
The first statement of \ref{fct:focal} follows from the proof of \cite[Lem.~3.3]{Kiermaier-2022-DCC90[6]:1335-1345} and $\lambda_{0,2} = q^2 + 1$.
The block counts in \ref{fct:blocks} are the numbers $\lambda_{1,1} = \lambda_{0,2} = q^2 + 1$ of \cite[Lem.~4.1]{Suzuki-1990-EuJC11[6]:601-607}; see also \cite[Sec.~2.2]{Kiermaier-2022-DCC90[6]:1335-1345}.
They are special cases of the intersection numbers of \cite{Kiermaier-Pavcevic-2015-JCD23[11]:463-480}.
\begin{enumerate}[(F1)]
	\item\label{fct:blocks}
		Every point of $H$ lies on exactly $q^2+1$ blocks contained in $H$, every $5$-subspace of $V$ contains exactly $q^2+1$ blocks, and two distinct blocks meet in at most a point.
		In particular, a solid contains at most one block and is called \emph{rich} if it contains a block and \emph{poor} otherwise.
	\item\label{fct:beta-flat}
		A $5$-subspace $F$ is a \emph{$\beta$-flat} with \emph{focal point} $P$ if all blocks in $F$ pass through $P$.
		The focal point of a $\beta$-flat is unique, and every point of $H$ is the focal point of at most one $\beta$-flat contained in $H$.
	\item\label{fct:focal}
		If $F \leq H$ is a $\beta$-flat with focal point $P$, then $\cD|^F = \cD|_P^H$, and the sets $B \setminus \{P\}$ for $B \in \cD|^F$ partition the points of $F$ other than $P$.
		A solid $S$ of $F$ is poor if and only if it does not contain $P$, and for each poor solid $S$ of $F$, the set $\{B \cap S : B \in \cD|^F\}$ is a line spread of $S$.
\end{enumerate}
For a hyperplane $H$, let $\cA_H$ be the set of focal points of $\beta$-flats contained in $H$ and, for $P \in \cA_H$, let $\beta_H(P)$ be the $\beta$-flat in $H$ with focal point $P$.
A point of $H$ is a focal point in $H$ if and only if the blocks in $H$ through it span a $5$-subspace: two such blocks already span a $5$-subspace, and, by \ref{fct:blocks}, if all of them are contained in it, these are precisely its $q^2+1$ blocks.
Otherwise, the blocks through the point in $H$ span $H$, and the point is called a non-focal point in $H$.

The crucial feature of the map $\beta_H$ is that reciprocity is encoded by block incidence: membership of one focal point in the $\beta$-flat of another is equivalent, for distinct focal points, to the existence of a block in $H$ containing both.
This is an immediate consequence of \ref{fct:focal} and underlies the construction of a symplectic polarity in \cite[Lem.~2.2]{Thomas-1996-GeomDed63[3]:247-253}.

\begin{lemma}\label{lem:focal-partial-polarity}
	$(\cA_H,\beta_H)$ is a partial symplectic polarity of $\PG(H)$ with $\dim(H) = 6$.
\end{lemma}

\begin{proof}
	\ref{def:psp:selfpolar} holds by definition and \ref{def:psp:injective} by \ref{fct:beta-flat}.
	Let $P, Q \in \cA_H$ be distinct with $Q \in \beta_H(P)$.
	By \ref{fct:focal}, $Q$ lies on a block $B \leq \beta_H(P)$ through $P$.
	As $B$ is a block in $H$ through $Q$, \ref{fct:focal} gives $B \leq \beta_H(Q)$, so $P \in \beta_H(Q)$.
	This shows \ref{def:psp:symmetric}.
\end{proof}

The following characterization is implicit in the proof of \cite[Prop.~1.2]{Thomas-1996-GeomDed63[3]:247-253}; the forward implication is stated explicitly in \cite[Lem.~3.8]{Kiermaier-2022-DCC90[6]:1335-1345}.

\begin{lemma}\label{lem:alpha-local}
	A point $P$ is an $\alpha$-point if and only if it is a focal point in every hyperplane $H$ containing $P$.
\end{lemma}

\begin{proof}
	First, suppose that $P$ is an $\alpha$-point, and let $H$ be a hyperplane containing $P$.
	By \ref{fct:blocks}, there are two distinct blocks $B, B' \in \cD|_P^H$, and $F = B + B'$ is a $5$-subspace of $H$, as $B \cap B' = P$.
	As $\Der_P(\cD)$ is geometric, $F/P$ is partitioned by its spread lines, so $F$ contains $q^2 + 1$ blocks through $P$.
	By \ref{fct:blocks}, these are all blocks in $F$, so $F$ is a $\beta$-flat with focal point $P$, and $P \in \cA_H$.

	Conversely, suppose that $P$ is a focal point in every hyperplane containing it.
	Let $B, B' \in \cD|_P$ be distinct, put $F = B + B'$, and choose a hyperplane $H$ containing $F$.
	By \ref{fct:focal}, both blocks are contained in $\beta_H(P)$, so $F = \beta_H(P)$, since both subspaces have dimension $5$.
	By the same fact, $F/P$ is partitioned by lines of $\Der_P(\cD)$.
	Since this holds for the span of any two distinct lines of $\Der_P(\cD)$, the derived spread is geometric.
\end{proof}

\subsection{Agreement with a symplectic polarity}

Let $\perp$ be a symplectic polarity of $\PG(H)$.
A block in $H$ is called \emph{isotropic} if it is totally isotropic, and \emph{non-isotropic} otherwise.
For a non-isotropic block $B$, the form has even and positive rank on $B$, so $B \cap B^\perp$ is a point, the \emph{radical point} of $B$.
As in Section~\ref{sec:psp}, a point $P \in \cA_H$ with $\beta_H(P) = P^\perp$ is called an agreement point.

The following argument generalizes the binary argument in \cite[Lems.~5.4--5.6 and the proof of Th.~5.7]{Kurz-2026-arXiv:2611.30333}.
The construction of disjoint spreads in a common solid already occurs in \cite[Sec.~2]{Heden-Sissokho-2016-ArsComb124:161-164} and \cite[Lems.~3.4 and~3.10]{Kiermaier-2022-DCC90[6]:1335-1345}.
Beyond allowing arbitrary $q$, the crucial step is to work with sets of agreement points without requiring the partial symplectic polarity to extend.

We distinguish two kinds of agreement points according to whether all blocks through them in $H$ are isotropic.
Two non-orthogonal points of the first kind give rise to disjoint spreads in a common symplectic solid.
The points of the second kind can be counted using the non-isotropic blocks: each such block contains at most one agreement point, whereas every agreement point of this kind lies on at least two non-isotropic blocks.
Together, these two observations provide the basis for the bound on agreement points below.

\begin{lemma}\label{lem:agreement-blocks}
	Let $\perp$ be a symplectic polarity of $\PG(H)$.
	\begin{enumerate}[(a)]
		\item\label{lem:agreement-blocks:agreement}
			If a non-isotropic block $B$ in $H$ contains an agreement point, this point is the radical point of $B$.
			In particular, a non-isotropic block in $H$ contains at most one agreement point.
		\item\label{lem:agreement-blocks:parity}
			No agreement point lies on exactly one non-isotropic block in $H$.
		\item\label{lem:agreement-blocks:spreads}
			Two non-orthogonal agreement points lying only on isotropic blocks in $H$ give rise to two disjoint spreads of $W(q)$.
			For each of the two points which is an $\alpha$-point, the corresponding spread is Desarguesian.
	\end{enumerate}
\end{lemma}

\begin{proof}
	Part~\ref{lem:agreement-blocks:agreement}:
	If $P$ is an agreement point, every block of $H$ through $P$ lies in $\beta_H(P) = P^\perp$ by \ref{fct:focal}, so $P$ is the radical point of each non-isotropic block through it.

	Part~\ref{lem:agreement-blocks:parity}:
	Let $P$ be an agreement point.
	By \ref{fct:focal}, all blocks in $H$ through $P$ lie in $\beta_H(P) = P^\perp$.
	The form induces a nondegenerate alternating form on the $4$-dimensional quotient $P^\perp/P$; the set $\{B/P : B \in \cD|_P^H\}$ is a line spread of $P^\perp/P$, and $B$ is isotropic if and only if $B/P$ is totally isotropic.
	Now apply Lemma~\thmref{lem:spread-parity}.

	Part~\ref{lem:agreement-blocks:spreads}:
	Let $P, Q$ be non-orthogonal agreement points lying only on isotropic blocks in $H$.
	Then the form is nondegenerate on the solid $S = (P + Q)^\perp$, and $P, Q \notin S$.
	By \ref{fct:focal}, $S$ is a poor solid of $\beta_H(P) = P^\perp$, and $\{B \cap S : B \in \cD|_P^H\}$ is a line spread of $S$; as these blocks are isotropic, it is a spread of the generalized quadrangle $W(q)$ defined by the form on $S$.
	The same holds for $Q$.
	A common line of these two spreads would lie in a block through $P$ and in a block through $Q$, which are distinct, since the blocks through $P$ lie in $\beta_H(P) = P^\perp \not\ni Q$; this contradicts \ref{fct:blocks}.

	If $P$ is an $\alpha$-point, the spread $\{B/P : B \in \cD|_P^H\}$ of $P^\perp/P$ is Desarguesian: in the field extension model of $\Der_P(\cD)$, the solid $P^\perp/P$ is partitioned by spread lines and is thus an $\F_{q^2}$-subspace of dimension $2$.
	The linear isomorphism $S \to P^\perp/P$ induced by the quotient map takes each line $B \cap S$ to $B/P$.
	So the corresponding spread in $S$ is Desarguesian.
	The same applies to $Q$.
\end{proof}

\begin{proposition}\label{prop:almost}
	Let $\perp$ be a symplectic polarity of $\PG(H)$, and let $\cA'_{=}$ be any set of agreement points.
	Suppose that either all points of $\cA'_{=}$ are $\alpha$-points or $W(q)$ has no two disjoint spreads.
	Then
	\[
		\qn{6} - \#\cA'_{=} \geq \sigma_q := \frac{2q^4(q+1)(q^2+q+1)}{3q^2+2q+1}.
	\]
\end{proposition}

\begin{proof}
	Put $s = \qn{6} - \#\cA'_{=}$, and let $a$ be the number of points of $\cA'_{=}$ which lie only on isotropic blocks in $H$.
	By Lemma~\thmref{lem:agreement-blocks}\ref{lem:agreement-blocks:spreads}, Fact~\thmref{fct:desarguesian-spread-intersection}, and the hypothesis, any two such points are orthogonal, so they span a totally isotropic subspace and $a \leq \qn{3}$.

	Let $b$ be the number of non-isotropic blocks in $H$.
	By Lemma~\thmref{lem:agreement-blocks}\ref{lem:agreement-blocks:agreement}, every such block contains at least $q^2+q$ points outside $\cA'_{=}$.
	As each point of $H$ lies on $q^2+1$ blocks in $H$ by \ref{fct:blocks}, we have $b(q^2+q) \leq (q^2+1)s$.
	On the other hand, each of the $\#\cA'_{=}-a$ points of $\cA'_{=}$ which lie on non-isotropic blocks lies on at least two of them, by Lemma~\thmref{lem:agreement-blocks}\ref{lem:agreement-blocks:parity}.
	Since each non-isotropic block contains at most one agreement point, $\#\cA'_{=}-a \leq b/2$.
	Hence
	\[
		\qn{6} = s + \#\cA'_{=} \leq s+a+\frac{b}{2}
			\leq s + \qn{3} + \frac{q^2+1}{2(q^2+q)}s,
	\]
	and $\qn{6} - \qn{3} = q^3(q^2+q+1)$ gives the claim.
\end{proof}

By Fact~\thmref{fct:two-spreads}, for $q$ prime or even, the proposition applies to arbitrary sets of agreement points.
For general $q$, it applies to sets of agreement points consisting of $\alpha$-points.
In either case, it gives
\begin{equation}\label{eq:sigma}
	\qn{6} - \#\cA'_{=} \geq \sigma_q > \frac{2}{3}q^5,
\end{equation}
since $3(q+1)(q^2+q+1)-q(3q^2+2q+1) = 4q^2+5q+3 > 0$.

\subsection{Bounds on the number of non-\texorpdfstring{$\alpha$}{alpha}-points}

To turn the obstruction to agreement into a bound on the size of the domain, we restrict the partial symplectic polarity to a prescribed number of points and apply the extension theorem or the reconstruction machinery underlying its proof.

\begin{theorem}\label{thm:alpha}
	Let $q$ be a prime power, and let $\cD$ be a $q$-analog of the Fano plane.
	Put
	\[
		\nu_q =
		\begin{cases}
			32 & \text{if } q = 2,\\
			163 & \text{if } q = 3,\\
			577 & \text{if } q = 4,\\
			1+\lceil q/2\rceil q^4-2q^3 & \text{if } q \geq 5.
		\end{cases}
	\]
	\begin{enumerate}[(a)]
		\item\label{thm:alpha:general}
			Every hyperplane contains at least $\nu_q$ non-$\alpha$-points.
		\item\label{thm:alpha:focal}
			If $W(q)$ has no two disjoint spreads, in particular if $q$ is prime or even, then every hyperplane contains at least $\nu_q$ points which are non-focal in that hyperplane.
	\end{enumerate}
	Moreover, $\cD$ has at least $q\nu_q+1$ non-$\alpha$-points.
\end{theorem}

\begin{proof}
	Let $H$ be a hyperplane.
	Suppose that the assertion to be proved fails in $H$, and choose a set $\cA$ of $\qn{6}-(\nu_q-1)$ points of $H$ consisting of $\alpha$-points in Part~\ref{thm:alpha:general} and focal points in Part~\ref{thm:alpha:focal}.
	In the latter case, we assume that $W(q)$ has no two disjoint spreads.
	In both cases, $\cA \subseteq \cA_H$ by Lemma~\thmref{lem:alpha-local} and the definition of $\cA_H$.
	Put $\pi = \beta_H|_\cA$, so that $(\cA,\pi)$ is a partial symplectic polarity of $\PG(H)$ by Lemma~\thmref{lem:focal-partial-polarity}.
	We apply the previous results to the $6$-dimensional space $H$ with $x = \nu_q-1$.
	For any symplectic polarity, the set $\cA_{=}$ of agreement points of $(\cA,\pi)$ satisfies the hypothesis of Proposition~\thmref{prop:almost}.
	Consequently, with $s = x+e = \qn{6}-\#\cA_{=}$ as in Section~\ref{sec:psp}, we have $s \geq \sigma_q > 2q^5/3$ by \eqref{eq:sigma}.
	In the following, we construct a symplectic polarity for which $s < \sigma_q$.

	For $q = 2$, we have $x = 31 < 2q^4$, so Theorem~\thmref{thm:exact} gives an extension and $s = x < \sigma_2$.
	For $q = 3$, we have $x = 162 = 2q^4$, so, by Theorem~\thmref{thm:exact}, the restriction either has an extension or arises from the transposition construction.
	In either case, there is a symplectic polarity with at most two deviations, giving $s \leq 164 < \sigma_3$.

	From now on, suppose that $q \geq 4$.
	We use the notation $h,c,W$ of Section~\ref{sec:lines}, with $H_0$ denoting a reference hyperplane of $H$.
	By Fact~\thmref{fct:variance}, applied to the $\qn{6}-x$ distinct assigned hyperplanes, and $q\qn{5} = \qn{6}-1$, we can choose a reference point $P$ with assigned hyperplane $H_0$ containing $y = x_{H_0}$ holes such that
	\[
		\abs{y - \frac{x\qn{5}}{\qn{6}}} \leq \sqrt{\frac{q^4x}{\qn{6}}}
		\qquad\text{and}\qquad
		0 < \frac{x}{q} - \frac{x\qn{5}}{\qn{6}} = \frac{x}{q\qn{6}} < \frac{1}{q}.
	\]

	Let $q \geq 5$ and put $k = \lceil q/2\rceil$, so $x = kq^4-2q^3$.
	Since $x < \qn{6}$ and $k \leq 3q/5$, the choice of $y$ gives
	\[
		\frac{x}{q}-q^2-\frac{1}{q} < y < \frac{x}{q}+q^2 < \frac{2}{3}q^4.
	\]
	By Lemma~\thmref{lem:classes}, $h < 2(q-1)$, and
	\[
		c
		\,\geq\, q^5 - \frac{q}{k}(x-y) - qh
		\,>\, q^4 + \frac{2q-3}{k}q^3 - \frac{1}{k} - 2q(q-1)
		\,>\, q^4 + \frac{7}{4}q^3,
	\]
	where $(2q-3)/k \geq 7/3$ and $1/k + 2q(q-1) < 2q^3/5$.
	Hence, $W = H$ and $c+1 > \qn{4}$, so Lemma~\thmref{lem:form} gives a symplectic polarity with at least $c+1$ agreement points on the restriction.
	As $\qn{5} < q^4 + 5q^3/4$, we have $\#\cA_{=} - \qn{5} > q^3/2$.
	By \eqref{eq:near-extension},
	\[
		e \leq \frac{(q-1)(\qn{6}-\#\cA_{=})}{\#\cA_{=} - \qn{5}} < \frac{2(q-1)\qn{6}}{q^3} < 2q^3.
	\]
	Hence, $s = x+e < kq^4 < 2q^5/3$, a contradiction.

	For $q = 4$, we have $x = 576$.
	Since $\abs{y - x/q} \leq \sqrt{q^4x/\qn{6}}+x/(q\qn{6}) < 11$, we have $q^4/2 \leq y \leq 2q^4/3$.
	Using Lemma~\thmref{lem:classes}, we have
	\[
		c \geq -\frac{q^4}{2}+2y-12\frac{y}{q^4-y} \geq \frac{q^4}{2}-24 > \frac{2q^4}{5}.
	\]
	So $\dim(W) \geq 5$, $c+1 > \qn{4}$, and $x-y < 3q^4$.
	Apply Lemma~\thmref{lem:form}.
	If $W$ is a hyperplane of $H$, the agreement points include $P$, the $c$ points of the large classes, and all points of the restricted domain outside $H_0 \cup W$, so their number is at least $1+c+3q^4-x+y > 8q^4/5$.
	If $W = H$, all points of the restricted domain outside $H_0$ are agreement points, so, together with $P$, their number is at least $1+4q^4-x+y > 8q^4/5$.
	Thus, $s < \qn{6}-8q^4/5 < (4-1/4)q^4$, and, by \eqref{eq:deviation}, we have $e < 45$.
	Hence, $s < 621 < 2q^5/3$, a contradiction.

	Finally, let $\cN$ be the set of non-$\alpha$-points.
	Every point lies in $\qn{6}$ of the $\qn{7}$ hyperplanes, so Part~\ref{thm:alpha:general} gives
	\[
		\qn{6}\cdot\#\cN = \sum_H \#(\cN \cap H) \geq \qn{7}\nu_q.
	\]
	Since $\qn{7} = q\qn{6}+1$ and $0 < \nu_q \leq \qn{6}$, we get $\#\cN \geq q\nu_q+1$.
\end{proof}

\begin{table}[ht]
	\centering
	\small
	\begin{tblr}{colspec={rrrrrr}}
		\toprule
		& \SetCell[c=3]{c} in a hyperplane & & & \SetCell[c=2]{c} in total & \\
		\cmidrule[lr]{2-4} \cmidrule[lr]{5-6}
		$q$ & previous & new & new, \% & previous & new \\
		\midrule
		$2$ & $\mathbf{41}$ & $32$ & $50.8$ & $\mathbf{105}$ & $65$ \\
		$3$ & $1$ & $\mathbf{163}$ & $44.8$ & $4$ & $\mathbf{490}$ \\
		$4$ & $1$ & $\mathbf{577}$ & $42.3$ & $5$ & $\mathbf{2309}$ \\
		$5$ & $1$ & $\mathbf{1626}$ & $41.6$ & $6$ & $\mathbf{8131}$ \\
		$7$ & $1$ & $\mathbf{8919}$ & $45.5$ & $8$ & $\mathbf{62\,434}$ \\
		$8$ & $1$ & $\mathbf{15\,361}$ & $41.0$ & $9$ & $\mathbf{122\,889}$ \\
		$9$ & --- & $\mathbf{31\,348}$ & $47.2$ & $1$ & $\mathbf{282\,133}$ \\
		$11$ & $1$ & $\mathbf{85\,185}$ & $48.1$ & $12$ & $\mathbf{937\,036}$ \\
		$13$ & $1$ & $\mathbf{195\,534}$ & $48.6$ & $14$ & $\mathbf{2\,541\,943}$ \\
		$16$ & $1$ & $\mathbf{516\,097}$ & $46.1$ & $17$ & $\mathbf{8\,257\,553}$ \\
		$17$ & $1$ & $\mathbf{741\,864}$ & $49.2$ & $18$ & $\mathbf{12\,611\,689}$ \\
		$19$ & $1$ & $\mathbf{1\,289\,493}$ & $49.3$ & $20$ & $\mathbf{24\,500\,368}$ \\
		$23$ & $1$ & $\mathbf{3\,333\,759}$ & $49.5$ & $24$ & $\mathbf{76\,676\,458}$ \\
		$25$ & --- & $\mathbf{5\,046\,876}$ & $49.6$ & $1$ & $\mathbf{126\,171\,901}$ \\
		$27$ & --- & $\mathbf{7\,400\,809}$ & $49.7$ & $1$ & $\mathbf{199\,821\,844}$ \\
		\bottomrule
	\end{tblr}
	\caption{Lower bounds on the number of non-$\alpha$-points.}
	\label{tab:alpha}
\end{table}

Table~\ref{tab:alpha} compares the new lower bounds on the number of non-$\alpha$-points from Theorem~\thmref{thm:alpha}\ref{thm:alpha:general} with earlier bounds for all prime powers $q \leq 27$, and, for each comparison, bold marks the stronger of the two bounds.
The column ``new, \%'' gives the new bound for a hyperplane as a percentage of the $\qn{6}$ points of a hyperplane.
For $q \geq 3$ prime or even, the earlier bound of one non-$\alpha$-point per hyperplane is from \cite[Th.~2]{Kiermaier-2022-DCC90[6]:1335-1345}.
This implies the previous total bound $q+1$, since at most $q\qn{6}$ of the $\qn{7} = q\qn{6}+1$ hyperplanes meet a set of at most $q$ points.
For $q = 2$, we quote the bound of Kurz~\cite[Cor.~6.12]{Kurz-2026-arXiv:2611.30333} for a hyperplane and the bound of Braun~\cite{Braun-2026-arXiv:2612.20612} for the total (equivalently, at most $22$ $\alpha$-points); both bounds are stronger than ours.
For the odd non-prime values $q \in \{9,25,27\}$, the comparison is with the bound of one non-$\alpha$-point due to Thomas~\cite{Thomas-1996-GeomDed63[3]:247-253}.
For large $q$, we have $\nu_q = (\frac{1}{2}+o(1))q^5$, which is asymptotic to half the points of a hyperplane, for arbitrary $q$.
The same bound for the number of non-focal points in Theorem~\thmref{thm:alpha}\ref{thm:alpha:focal} expresses a stronger structural restriction on each hyperplane.
For comparison, the agreement obstruction of Proposition~\thmref{prop:almost} has $\sigma_q = (\frac{2}{3}+o(1))q^5$; the loss in our approach arises in passing from partial data to a symplectic polarity with sufficiently many agreement points.

\section{Concluding remarks}
\label{sec:conclusion}

The extension theorem is the core of this article.
Its proof provides more than the sharp extension threshold: the construction in Section~\ref{sec:lines} can produce a symplectic polarity agreeing with a given partial one at many points even when the number of holes is much larger than the threshold.
This is the feature which makes the application to $q$-analogs of the Fano plane possible.

The purpose of Section~\ref{sec:application} is to illustrate this strength in a concrete setting.
We have therefore given precedence to a unified and transparent application, requiring relatively little additional theory specific to the $q$-analog of the Fano plane, over the optimization of lower-order terms in the resulting bounds.

The bounds on $\alpha$-points should be seen in perspective.
The existence of a $q$-analog of the Fano plane is open for every prime power $q$, and, if there is none, these bounds hold vacuously.
Even a proof that there are no $\alpha$-points at all would not settle the existence question, since a non-$\alpha$-point only excludes the geometric line spread, arguably the most attractive one among the many isomorphism types of line spreads of $\PG(5,q)$, as its derived design.
Hence, we do not expect refined bounds on $\alpha$-points alone to lead to a proof of non-existence; their value lies in the structural information they provide on a putative $q$-analog of the Fano plane.

\section*{Acknowledgments}

After the publication of~\cite{Kiermaier-2022-DCC90[6]:1335-1345} in~2022, the author repeatedly explored ways to strengthen the results.
These investigations led to the question of extendibility of partial symplectic polarities and to substantially improved bounds on $\alpha$-points, both for $q$ even or prime and for arbitrary $q$.

In preparing the manuscript in December~2026, the author made use of the AI systems Claude (Anthropic) and ChatGPT (OpenAI).
Besides assisting with the formulation and with checking the proofs, the AI systems suggested improvements of some of the results on their own initiative.
This led to an extensive dialogue of more than 100 prompts, in which the structural constraints underlying the problem were examined in depth and a variety of approaches were explored, resulting in substantial further improvements.

\printbibliography

\end{document}